\documentclass[hidelinks,onefignum,onetabnum]{siamart251216}

\usepackage{amsfonts,amsmath,amssymb}
\usepackage{graphicx}
\usepackage{quantikz}
\usepackage{placeins}

\ifpdf
  \DeclareGraphicsExtensions{.eps,.pdf,.png,.jpg}
\else
  \DeclareGraphicsExtensions{.eps}
\fi

\newsiamremark{remark}{Remark}
\newsiamremark{hypothesis}{Hypothesis}
\newsiamremark{assumption}{Assumption}
\crefname{hypothesis}{Hypothesis}{Hypotheses}
\newsiamthm{claim}{Claim}
\newsiamremark{fact}{Fact}
\crefname{fact}{Fact}{Facts}

\headers{Quantum Block Encodings of Spectral Tau Discretizations for PDEs}{Xinyu Liu, Kaifeng Bu, and Xiangxiong Zhang}

\title{Quantum Block Encodings of Spectral Tau Discretizations for Partial Differential Equations\thanks{\textbf{Funding:} K. B. was supported by NSF grant DMS-2606749. X.Z. was supported by a Simons Foundation Travel Support for Mathematicians grant (SFI-MPS-TSM-00021912).}}

\author{Xinyu Liu\thanks{Department of Mathematics, The Ohio State University, Columbus, OH
  (\email{liu.12165@osu.edu},
  \email{bu.115@osu.edu}).}
\and Kaifeng Bu\footnotemark[2] \thanks{Department of Physics, Harvard University, Cambridge, MA.}
\and Xiangxiong Zhang\thanks{Department of Mathematics, Purdue University, West Lafayette, IN
  (\email{zhan1966@purdue.edu}).}}

\ifpdf
\hypersetup{
  pdftitle={Quantum Block Encodings of Spectral Tau Discretizations for Partial Differential Equations},
  pdfauthor={Xinyu Liu, Kaifeng Bu, and Xiangxiong Zhang}
}
\fi

\begin{document}

\maketitle

\begin{abstract}
We present explicit quantum block encodings of spectral tau discretizations for boundary value problems in arbitrary dimensions, for use in quantum linear system algorithms. The construction is based on the tau method in Jacobi coefficient space, which leads to banded matrices with one additional row per boundary condition. This structure allows the differential operator and the boundary conditions to be encoded by separate circuits. The encodings handle variable coefficients and general boundary conditions, including nonlocal ones. Boundary conditions can be replaced without changing the circuit for the operator. The gate count per call grows linearly with the number of coefficients per dimension, and nearly linearly with the dimension for the Laplacian. Numerical experiments in one to three dimensions show spectral convergence and confirm that the circuits reproduce the tau matrices to rounding error. The encodings offer the potential for spectrally accurate quantum solvers for boundary value problems with general boundary conditions.
\end{abstract}



\section{Introduction}\label{sec:intro}

Boundary value problems for partial differential equations (PDEs) arise throughout science and engineering. Their numerical solution suffers from the curse of dimensionality: with $N$ unknowns per dimension, a tensor-product discretization has $N^d$ unknowns in $d$ dimensions. Classical solvers must store all of them unless the solution admits a low-rank approximation \cite{BeylkinMohlenkamp2005,StrossnerKressner2023}. In contrast, a quantum state holds them in the amplitudes of $d\log_2N$ qubits. This has motivated quantum algorithms for linear ordinary differential equations \cite{Berry2014,BerryChildsOstranderWang2017} and for PDEs ranging from the Poisson and heat equations to electromagnetic scattering \cite{CaoEtAl2013,LindenMontanaroShao2022,CladerJacobsSprouse2013,MontanaroPallister2016,JinLiuYu2024}; see \cite{Li2026QuantumPath} for an overview. Comparisons with classical solvers indicate that the quantum speedup grows with the dimension \cite{MontanaroPallister2016} and is at most polynomial when the dimension is fixed \cite{MontanaroPallister2016,LindenMontanaroShao2022}. With such limited speedups, a quantum solver needs a discretization that is accurate with few unknowns and an efficient circuit for its matrix.

Many quantum solvers for PDEs rely on a quantum linear system algorithm \cite{HarrowHassidimLloyd2009,ChildsKothariSomma2017,Costa2022}. Such an algorithm makes repeated calls to a block encoding of the matrix, a unitary circuit whose top-left block is the matrix divided by a normalization factor \cite{Gilyen2019,Costa2022}. Explicit block encodings have been constructed for finite-difference and related grid-based discretizations with various local boundary conditions \cite{KharaziEtAl2025,GuseynovHuangLiu2026,ChenLiuXuWang2026,HogancampEtAl2026,BoutotDsouza2026,LiangLiu2026}, in some cases with polylogarithmically many gates per call \cite{KharaziEtAl2025,GuseynovHuangLiu2026,HogancampEtAl2026}. Although such circuits can be efficient, discretizations of fixed order converge only algebraically, so $N$ must grow polynomially in $1/\varepsilon$ to reach an accuracy $\varepsilon$.

Spectral methods can converge exponentially for smooth solutions, requiring only $N=\mathcal O(\log(1/\varepsilon))$ unknowns per dimension \cite{Trefethen2019ATAP}. Quantum spectral methods exploit this property \cite{ChildsLiu2020,ChildsLiuOstrander2021,FebriantoEtAl2026,WangChen2026}. However, for non-periodic problems they have mostly been limited to Dirichlet boundary conditions and constant coefficients. The extension to Neumann or mixed boundary conditions and to variable coefficients was posed as an open question in \cite{ChildsLiuOstrander2021}, because the quantum Fourier transform no longer yields a sparse system in these cases. The exceptions use homogeneous or pointwise constraints \cite{WuEtAl2025,Paine2026,PfefferEtAl2025} or assume oracles for the coefficients \cite{RonaghEtAl2026}. Moreover, spectral discretizations are expected to be harder to block encode than finite differences, since their matrices lack a sparse and regularly repeating structure \cite{KharaziEtAl2025}.

In this paper, we consider the tau method in Jacobi coefficient space \cite{Lanczos1938,OlverTownsend2013}, which has a sparse structure of its own. There, differentiation, basis conversion, and multiplication by a polynomial are banded \cite{OlverTownsend2013,OlverSlevinskyTownsend2020}, so variable coefficients given by polynomials preserve this structure. Each boundary condition replaces one row \cite{OlverTownsend2013}. The one-dimensional tau matrix is therefore a banded matrix plus one rank-one row per boundary condition, and the $d$-dimensional tau matrix is assembled from these two parts by tensor products. Local and nonlocal boundary conditions differ only in the boundary rows, and nonhomogeneous data enter only the right-hand side.

The main contribution of this work is a set of explicit block encodings for this discretization, with variable coefficients and general boundary conditions in arbitrary dimensions. Using standard primitives \cite{Gilyen2019,CampsLinVanBeeumenYang2024,SunderhaufCampbellCamps2024}, we encode the banded part diagonal by diagonal and each boundary row by a rank-one circuit, and combine the two by a linear combination of unitaries (LCU) \cite{ChildsWiebe2012}. Variable coefficients are handled by the same construction without requiring oracles for the coefficients. The circuits for the operator and for the boundary conditions are independent, so either can be replaced without changing the other. Such a separation is known for grid discretizations with local boundary conditions \cite{KharaziEtAl2025,GuseynovHuangLiu2026,SchleichEtAl2025} and for homogeneous point and line constraints in Chebyshev coefficient space \cite{WuEtAl2025}. To the best of our knowledge, this is the first explicit block encoding of a spectral discretization of non-periodic problems in which general boundary conditions, local or nonlocal, can be replaced directly.

We show that one call to the encoding requires a number of gates that is linear in $N$ and polynomial in $d$. For the Laplacian, we introduce a shared encoding that applies the basis conversions once for all axes and reduces this number from $\mathcal O(d^2N)$ to $\mathcal O(dN+d\log_2d)$. As a demonstration, we consider boundary value problems in one to three dimensions with different boundary conditions and variable coefficients. The discretization converges spectrally, and the simulated circuits reproduce the tau matrices to rounding error.

The paper is organized as follows. \Cref{sec:prelim} formulates the boundary value problems and the tau method. \Cref{sec:block_encoding} constructs the block encodings in one and $d$ dimensions. \Cref{sec:complexity} analyzes the gate complexity and relates the number of calls to the effective condition number. \Cref{sec:numerical} presents the numerical experiments, and \cref{sec:conclusions} concludes the paper.

\section{Problem formulation and preliminaries}\label{sec:prelim}
\subsection{Boundary value problem}
We first consider the one-dimensional problem on $\Omega=[-1,1]$,
\begin{equation}\label{eq:1d_pde}
    \mathcal{L}u:=\sum_{j=0}^{s}\rho_j(x)\frac{d^j u}{dx^j} = f,
    \qquad
    \mathcal{B}_i[u]=g_i,\quad i=1,\ldots, s,
\end{equation}
where $\mathcal{L}$ is a differential operator of order $s$, each $\rho_j$ is a polynomial, and the $\mathcal{B}_i$ are real linear functionals, as in Dirichlet, Neumann, Robin, mixed, integral, or multipoint conditions.

For the multidimensional domain $\Omega=[-1,1]^d$, we consider differential operators with $n_{\text{sep}}$ separable terms that
\begin{equation}\label{eq:multidim_operator}
    \mathcal{L}u:=\biggl(\sum_{p=1}^{n_{\text{sep}}}\mathcal{L}_{p,1}\otimes\cdots\otimes\mathcal{L}_{p,d}\biggr) u=f,
    \qquad
    \mathcal L_{p,i}=\sum_{j=0}^{s_i}\rho_{p,i,j}(x_i)\,\partial_{x_i}^{j},
\end{equation}
with boundary conditions
\begin{equation}\label{eq:multidim_bc}
    \mathcal{B}_{i,j}[u]=g_{i,j},\quad i=1,\ldots,d,\quad j=1,\ldots, s_i.
\end{equation}
Here $s_i$ is the order of $\mathcal L$ in the coordinate $x_i$, and each $\rho_{p,i,j}$ is a polynomial. The functional $\mathcal B_{i,j}$ acts on this coordinate as in \cref{eq:1d_pde} and the boundary data $g_{i,j}$ depend only on the other $d-1$ coordinates. The form \cref{eq:multidim_operator} also covers polynomial coefficients in several coordinates, which are finite sums of products of one-variable polynomials.

\subsection{Jacobi polynomials and banded assembly}
\begin{definition}[Jacobi polynomials]
For $\alpha,\beta>-1$, the Jacobi polynomials $\{P_n^{(\alpha,\beta)}\}_{n\ge0}$ are orthogonal on $[-1,1]$ with respect to the weight $\omega^{(\alpha,\beta)}(x)=(1-x)^{\alpha}(1+x)^{\beta}$:
\begin{equation*}
    \int_{-1}^{1}P_m^{(\alpha,\beta)}P_n^{(\alpha,\beta)}\,
\omega^{(\alpha,\beta)}\,dx=h_n^{(\alpha,\beta)}\delta_{mn}.
\end{equation*}
We use the normalization
\[
P_n^{(\alpha,\beta)}(1)=\binom{n+\alpha}{n}.
\]
\end{definition}
We approximate the solution of \cref{eq:1d_pde} by
\begin{equation*}
    u_{N}(x) = \sum_{k=0}^{N-1}\hat{u}_{k}P_{k}^{(\alpha,\beta)}(x),\quad \hat{u}=(\hat u_0,\ldots,\hat u_{N-1})^{T}.
\end{equation*}
To represent derivatives in coefficient space, we use the classical Jacobi differentiation identity \cite{Szego1975,ShenTangWang2011}: for $j\ge1$,
\begin{equation}\label{eq:jacobi-derivative}
\frac{d^j}{dx^j}P_k^{(\alpha,\beta)}(x)=
\begin{cases}
\displaystyle
\frac{\Gamma(k+\alpha+\beta+j+1)}
     {2^j\Gamma(k+\alpha+\beta+1)}
P_{k-j}^{(\alpha+j,\beta+j)}(x),
& k\ge j,\\
0, & k<j.
\end{cases}
\end{equation}
Thus differentiation lowers the polynomial degree by $j$ and shifts both Jacobi parameters by $j$.

For $1\le j\le s$, define the coefficient differentiation
matrix $\mathcal D_j^{(\alpha,\beta)}$ by
\begin{equation*}
\left[\mathcal D_j^{(\alpha,\beta)}\right]_{k-j,k}=
\frac{\Gamma(k+\alpha+\beta+j+1)}
     {2^j\Gamma(k+\alpha+\beta+1)},
\qquad j\le k<N,
\end{equation*}
with all other entries zero. Set $\mathcal D_0^{(\alpha,\beta)}=I_N$. Then
\begin{equation*}
\frac{d^j }{dx^j}u_N(x)=
\sum_{k=0}^{N-1}
\left(\mathcal D_j^{(\alpha,\beta)}\hat u\right)_k
P_k^{(\alpha+j,\beta+j)}(x),
\qquad 0\le j\le s.
\end{equation*}
Hence $\mathcal D_j^{(\alpha,\beta)}$ maps the coefficients of $u_N$ in the $(\alpha,\beta)$ basis to those of its $j$th derivative in the $(\alpha+j,\beta+j)$ basis.

Since $\mathcal L$ combines derivatives of different orders, its terms are represented in different Jacobi bases. We therefore convert their coefficients to a common basis before forming the coefficient matrix of $\mathcal L$. For $\lambda=0,\ldots,s-1$, define the one-step upward conversion matrix $S_\lambda$ \cite{OlverSlevinskyTownsend2020} by
\begin{equation*}
[S_\lambda]_{ij}=
\begin{cases}
1,
& i=j=0,\\
\dfrac{(j+\alpha+\beta+2\lambda+1)(j+\alpha+\beta+2\lambda+2)}
     {(2j+\alpha+\beta+2\lambda+1)(2j+\alpha+\beta+2\lambda+2)},
& i=j\ge 1,\\
\dfrac{(\alpha-\beta)(j+\alpha+\beta+2\lambda+1)}
     {(2j+\alpha+\beta+2\lambda)(2j+\alpha+\beta+2\lambda+2)},
& i=j-1,\quad j\ge1,\\
-\dfrac{(j+\alpha+\lambda)(j+\beta+\lambda)}
      {(2j+\alpha+\beta+2\lambda)(2j+\alpha+\beta+2\lambda+1)},
& i=j-2,\quad j\ge2,\\
0,
& \text{otherwise}.
\end{cases}
\end{equation*}
Here $i$ and $j$ index the output and input coefficients, respectively, with $0\le i,j<N$. The matrix $S_\lambda$ converts coefficients from the $(\alpha+\lambda,\beta+\lambda)$ basis to the $(\alpha+\lambda+1,\beta+\lambda+1)$ basis while preserving the represented polynomial.
Products of these matrices express all derivative terms in the common $(\alpha+s,\beta+s)$ basis. Define
\begin{equation*}\label{eq:promotion-j-to-s}
C_{j\to s}:=
\begin{cases}
S_{s-1}S_{s-2}\cdots S_j, & 0\le j<s,\\
I_N, & j=s.
\end{cases}
\end{equation*}
The rightmost factor acts first. Thus $C_{j\to s}$ converts
coefficients from the $(\alpha+j,\beta+j)$ basis to the
$(\alpha+s,\beta+s)$ basis.

Let $M_{\rho_j}\in\mathbb R^{N\times N}$ be the matrix of multiplication by $\rho_j$ in the $(\alpha+s,\beta+s)$ basis: $[M_{\rho_j}]_{ik}$ is the coefficient of $P_i^{(\alpha+s,\beta+s)}$ in $\rho_jP_k^{(\alpha+s,\beta+s)}$, $0\le i,k<N$. By orthogonality, $[M_{\rho_j}]_{ik}=0$ for $|i-k|>\deg\rho_j$ \cite{OlverTownsend2013,OlverSlevinskyTownsend2020}. The coefficient matrix of $\mathcal L$ is
\begin{equation}\label{eq:one-d-assembly}
L_N:= \sum_{j=0}^{s} M_{\rho_j}C_{j\to s}\mathcal D_j^{(\alpha,\beta)}.
\end{equation}
Since $C_{j\to s}\mathcal D_j^{(\alpha,\beta)}$ does not raise the degree, $L_N$ is the leading $N\times N$ block of the semi-infinite matrix representing $\mathcal L$; multiplying before converting can truncate high-degree modes and the result need not be this leading block \cite{OlverTownsend2013}. Nonpolynomial coefficients can be treated in the same way after replacing them by their Chebyshev interpolants \cite{Trefethen2019ATAP}.

For a nonzero matrix $A$, define its bandwidth by
\[ w(A):=\max\{|i-j|:A_{ij}\ne0\},\]
and set $w(0)=0$.

\begin{proposition}[Banded operator matrix]
\label{prop:banded-operator}
Let $\alpha,\beta>-1$ and $N>s$.
Every nonzero entry $[L_N]_{ik}$ satisfies
\begin{equation}\label{eq:bandwidth-formula}
-\max_{j:\rho_j\ne0}\{2s-j+\deg\rho_j\}
\le i-k\le
\max_{j:\rho_j\ne0}\{\deg\rho_j-j\}.
\end{equation}
In particular, $w(L_N)\le\max\limits_{j:\rho_j\ne0}\{2s-j+\deg\rho_j\}$, which is independent of $N$ and at most $2s$ for constant coefficients.
\end{proposition}

\begin{proof}
In the $j$th term of \cref{eq:one-d-assembly}, $\mathcal D_j^{(\alpha,\beta)}$ shifts entries by $j$ rows toward smaller row indices, each of the $s-j$ factors of $C_{j\to s}$ by at most two more, and $M_{\rho_j}$ by at most $\deg\rho_j$ rows in either direction, which gives \cref{eq:bandwidth-formula}.
\end{proof}
Bounds of this type are standard for ultraspherical and Jacobi discretizations \cite{OlverTownsend2013,OlverSlevinskyTownsend2020}.

\subsection{The tau method}
\subsubsection{One-dimensional formulation}
Define the weighted inner product
\begin{equation*}
\langle u,v\rangle_{\omega^{(\alpha+s,\beta+s)}}
:=
\int_{-1}^{1}
(1-x)^{\alpha+s}(1+x)^{\beta+s}u(x)v(x)\,dx.
\end{equation*}
The tau method seeks the approximation $u_N$ that satisfies
\begin{subequations}\label{eq:tau-conditions}
\begin{align}
\left\langle
\mathcal L u_N-f,\,
P_i^{(\alpha+s,\beta+s)}
\right\rangle_{\omega^{(\alpha+s,\beta+s)}}
&=0,
\quad 0\le i<N-s,
\label{eq:tau-weak}\\
\mathcal B_i[u_N]&=g_i,
\quad 1\le i\le s.
\label{eq:tau-bc}
\end{align}
\end{subequations}
The $s$ boundary conditions replace the residual tests with $N-s\le i<N$.

Since $L_N$ is a leading block, orthogonality makes \cref{eq:tau-weak} equivalent to
\begin{equation*}
\sum_{j=0}^{N-1} [L_N]_{ij}\hat u_j =\hat f_i, \quad 0\le i<N-s,
\end{equation*}
where $\hat f_i= \frac{1}{h_i^{(\alpha+s,\beta+s)}}\left\langle f,P_i^{(\alpha+s,\beta+s)} \right\rangle_{\omega^{(\alpha+s,\beta+s)}}$. The boundary equations take the form
\begin{equation*}
    \sum_{j=0}^{N-1} \mathcal B_i[P_j^{(\alpha,\beta)}]\hat u_j =g_i, \quad 1\le i\le s.
\end{equation*}
For endpoint conditions, the entries $\mathcal B_i[P_k^{(\alpha,\beta)}]$ follow from \cref{eq:jacobi-derivative} and the endpoint values $P_k^{(\alpha,\beta)}(1)=\binom{k+\alpha}{k}$ and $P_k^{(\alpha,\beta)}(-1)=(-1)^k\binom{k+\beta}{k}$; a multipoint condition on $u(1)-\gamma u(\xi)$ with $\xi\in(-1,1)$ uses the values $P_k^{(\alpha,\beta)}(\xi)$. For an integral condition, the polynomial identity $P_k^{(\alpha,\beta)}=\frac{2}{k+\alpha+\beta}\frac{d}{dx}P_{k+1}^{(\alpha-1,\beta-1)}$ gives
\begin{equation*}\label{eq:integral-row}
\int_{-1}^{1}P_k^{(\alpha,\beta)}\,dx=
\begin{cases}
2, & k=0,\\
\alpha-\beta, & k=1,\\
\dfrac{2\bigl[(\alpha)_{k+1}+(-1)^k(\beta)_{k+1}\bigr]}{(k+\alpha+\beta)(k+1)!}, & k\ge2,
\end{cases}
\end{equation*}
where $(a)_n=a(a+1)\cdots(a+n-1)$. This row is dense in general; for Legendre polynomials only its first entry is nonzero.

Combining these equations gives the tau matrix
\begin{equation*}\label{eq:tau-matrix}
[A_\tau]_{ij} :=
\begin{cases}
[L_N]_{ij}, & 0\le i<N-s,\\
\mathcal B_{i-N+s+1}[P_j^{(\alpha,\beta)}], & N-s\le i<N,
\end{cases}
\quad 0\le j<N.
\end{equation*}
With $P_{\text{bulk}}:=\operatorname{diag}(I_{N-s},0_s)$, we write
\begin{equation*}\label{eq:tau-matrix-split}
A_\tau=A_{\text{bulk}}+A_{\text{BC}},
\end{equation*}
where $A_{\text{bulk}}=P_{\text{bulk}}L_N$ and $A_{\text{BC}}=A_\tau-A_{\text{bulk}}$. Here $A_{\text{bulk}}$ contains the first $N-s$ banded residual rows, while $A_{\text{BC}}$ contains the final $s$ boundary rows and can be dense. The resulting linear system is
\begin{equation*}
A_\tau\hat u = b_{\tau},
\end{equation*}
where $b_{\tau}= (\hat f_0,\ldots,\hat f_{N-s-1},g_1,\ldots,g_s)^{T}$.

\subsubsection{Multidimensional formulation}
Let $x=(x_1,\ldots,x_d)\in\Omega=[-1,1]^d$. On each axis $i$, choose $\alpha_i,\beta_i>-1$ and use $N>s_i$ Jacobi polynomials. The approximation is
\begin{equation*}\label{eq:multidim_solution}
u_N(x) = \sum_{k_1=0}^{N-1}\cdots\sum_{k_d=0}^{N-1} \mathcal U_{k_1,\ldots,k_d} \prod_{i=1}^{d} P_{k_i}^{(\alpha_i,\beta_i)}(x_i),\quad \mathcal U\in\mathbb R^{N\times\cdots\times N}.
\end{equation*}
Applying \cref{eq:one-d-assembly} to each factor $\mathcal L_{p,i}$ in \cref{eq:multidim_operator} gives
\begin{equation*}\label{eq:multidim-factor}
L_{p,i,N} = \sum_{j=0}^{s_i} M_{\rho_{p,i,j}}C_{j\to s_i}^{(i)}\mathcal D_j^{(\alpha_i,\beta_i)}.
\end{equation*}
Here the superscript $(i)$ refers to the parameters $(\alpha_i,\beta_i)$. The matrix $L_{p,i,N}$ represents $\mathcal L_{p,i}$ with output coefficients in the $(\alpha_i+s_i,\beta_i+s_i)$ basis and is banded by \cref{prop:banded-operator}. For each multi-index $l=(l_1,\ldots,l_d)$ with $0\le l_i<N-s_i$, impose the residual condition
\begin{equation}\label{eq:multidim-residual}
\int_{\Omega} (\mathcal L u_N-f)(x)\prod_{i=1}^{d}\left[ P_{l_i}^{(\alpha_i+s_i,\beta_i+s_i)}(x_i) \omega^{(\alpha_i+s_i,\beta_i+s_i)}(x_i) \right]\,dx =0.
\end{equation}
Define the coefficients of $f$ in the same tensor-product basis by
\begin{equation*}\label{eq:multidim-forcing}
F_l :=
\dfrac{
\int_{\Omega}f(x)
\prod_{i=1}^{d}
\left[
P_{l_i}^{(\alpha_i+s_i,\beta_i+s_i)}(x_i)
\omega^{(\alpha_i+s_i,\beta_i+s_i)}(x_i)
\right]\,dx
}{
\prod_{i=1}^{d}
h_{l_i}^{(\alpha_i+s_i,\beta_i+s_i)}
},
\quad 0\le l_i<N.
\end{equation*}
Let $F=(F_l)\in\mathbb R^{N\times\cdots\times N}$.
By product orthogonality, \cref{eq:multidim-residual} is equivalent to
\begin{equation*}\label{eq:multidim-bulk-rows}
\sum_{k_1=0}^{N-1}\cdots\sum_{k_d=0}^{N-1}
\left(
\sum_{p=1}^{n_{\text{sep}}}
\prod_{i=1}^{d}
[L_{p,i,N}]_{l_i k_i}
\right)
\mathcal U_{k_1,\ldots,k_d}
=
F_l,
\qquad 0\le l_i<N-s_i.
\end{equation*}

For each axis, define $P_{\text{bulk},i}= \operatorname{diag}(I_{N-s_i},0_{s_i})$. With the last tensor index varying fastest, the bulk matrix is
\begin{equation}\label{eq:multidim-bulk}
A_{\text{bulk}}^{(d)}
:=
\left(\bigotimes_{i=1}^{d}P_{\text{bulk},i}\right)
\left(
\sum_{p=1}^{n_{\text{sep}}}
\bigotimes_{i=1}^{d}L_{p,i,N}
\right).
\end{equation}
Thus the retained residual equations can be written as
\begin{equation*}
A_{\text{bulk}}^{(d)}\operatorname{vec}(\mathcal U)
=
\left(\bigotimes_{i=1}^{d}P_{\text{bulk},i}\right)
\operatorname{vec}(F).
\end{equation*}
The projector retains $\prod\limits_{i=1}^{d}(N-s_i)$ residual rows and sets all remaining rows to zero.

For each axis $i$, embed its boundary functionals into $A_{\text{BC},i}\in\mathbb R^{N\times N}$:
\begin{equation*}\label{eq:axis-boundary-matrix}
[A_{\text{BC},i}]_{lk}
:=
\begin{cases}
0,
&0\le l<N-s_i,\\[4pt]
\mathcal B_{i,l-N+s_i+1}
[P_k^{(\alpha_i,\beta_i)}],
&N-s_i\le l<N,
\end{cases}
\qquad 0\le k<N.
\end{equation*}

Fix the axis order $1,\ldots,d$ and define
\begin{equation}\label{eq:multidim-boundary-matrix}
    A_{\text{BC}}^{(d)} := \sum_{i=1}^{d} \left(\bigotimes_{i'<i}P_{\text{bulk},i'}\right) \otimes A_{\text{BC},i} \otimes \left(\bigotimes_{i'>i}I_N\right),
\end{equation}
where empty tensor products are omitted. The term associated with axis $i$ occupies precisely the rows satisfying
\[
l_{i'}<N-s_{i'}\quad\text{for all }i'<i,
\qquad
l_i\ge N-s_i.
\]
Thus each non-bulk row is assigned to the first axis whose index lies in a boundary-row position. The assignments are disjoint and fill all $N^d-\prod\limits_{i=1}^{d}(N-s_i)$ non-bulk rows.

The multidimensional tau matrix is
\begin{equation*}\label{eq:multidim-tau}
A_\tau^{(d)}:= A_{\text{bulk}}^{(d)}+A_{\text{BC}}^{(d)}.
\end{equation*}

The right-hand side $b_\tau^{(d)}$ contains $F_l$ in the bulk rows and, in the boundary rows, the coefficients of $g_{i,j}$ in the original Jacobi bases, with the same row assignment. The resulting system is
\begin{equation}\label{eq:multidim-system}
A_\tau^{(d)}\hat u=b_\tau^{(d)}, \quad \hat u:=\operatorname{vec}(\mathcal U).
\end{equation}

We assume that $A_\tau^{(d)}$ is nonsingular and that the boundary data are compatible, $\mathcal B_{i',j'}[g_{i,j}]=\mathcal B_{i,j}[g_{i',j'}]$ for $i\ne i'$. For classical treatments of tensor-product boundary constraints and their elimination, see \cite{TownsendOlver2015,StrossnerKressner2023}.

\section{Block encoding of the tau matrix}
\label{sec:block_encoding}
The tau discretization reduces the boundary value problem to a linear system for the Jacobi coefficients. A quantum linear system algorithm accesses the matrix of this system through a block encoding, which we construct first in one dimension and then in higher dimensions using the tensor-product structure.
\subsection{One-dimensional construction}
In one dimension, the tau matrix splits as $A_\tau=A_{\text{bulk}}+A_{\text{BC}}$. We encode the two parts separately and then combine them.

\subsubsection{Bulk matrix encoding}
We begin with the bulk matrix $A_{\text{bulk}}$, which collects the banded rows of the tau matrix. Its banded structure allows us to encode it diagonal by diagonal and to combine the diagonals by an LCU.

Let $N=2^n$, where $n$ is the number of system qubits. We construct a block encoding \cite{Gilyen2019} of $A_{\text{bulk}}$, that is, a unitary $U_{\text{bulk}}$ satisfying
\begin{equation*}
    (\langle 0^{a_{\text{bulk}}}|\otimes I_N) U_{\text{bulk}} (|0^{a_{\text{bulk}}}\rangle\otimes I_N)=\frac{A_{\text{bulk}}}{\alpha_{\text{bulk}}},
\end{equation*}
where $a_{\text{bulk}}$ is the number of ancillary qubits and $\alpha_{\text{bulk}}>0$ is the normalization factor.

Define the cyclic shift operator $\Pi$ by
\begin{equation*}
    \Pi|k\rangle=|(k+1)\bmod N\rangle, \quad 0\le k<N.
\end{equation*}
By \cref{prop:banded-operator}, the bandwidth $w:=w(A_{\text{bulk}})$ is bounded independently of $N$. For each diagonal offset $\nu=-w,\ldots,w$, define
\begin{equation*}
    \Xi_\nu := \operatorname{diag}(a_{\nu,0},\ldots,a_{\nu,N-1}), \quad a_{\nu,k}:=
\begin{cases}
[A_{\text{bulk}}]_{k+\nu,k}, & 0\le k+\nu<N,\\
0, & \text{otherwise}.
\end{cases}
\end{equation*}
Let $\Lambda=\{\nu\in\{-w,\ldots,w\}:\Xi_\nu\ne0\}$, then
\begin{equation}\label{eq:diagonal-decomp}
    A_{\text{bulk}} = \sum_{\nu\in\Lambda}\Pi^\nu\Xi_\nu.
\end{equation}
The diagonal factor supplies the entry in column $k$, and $\Pi^\nu$ shifts it to row $k+\nu$.

For each $\nu\in\Lambda$, denote $\alpha_\nu=\max\limits_{0\le k<N}|a_{\nu,k}|.$  Using one amplitude ancilla, define the controlled rotation
\begin{equation*}\label{eq:diagonal-rotation}
    O_{\text{val}}^{(\nu)}:= \sum_{k=0}^{N-1} R_y\!\left(2\arccos\frac{a_{\nu,k}}{\alpha_\nu}\right)\otimes|k\rangle\langle k|,
\end{equation*}
where $R_y(\theta)$ denotes the single-qubit $y$-rotation that
\begin{equation*}
    R_y(\theta):=
    \begin{pmatrix}
    \cos(\theta/2)&-\sin(\theta/2)\\
    \sin(\theta/2)&\cos(\theta/2)
\end{pmatrix}.
\end{equation*}
Applying the shift after the rotation gives $U_\nu=(I_2\otimes\Pi^\nu)O_{\text{val}}^{(\nu)}$, which block encodes $\Pi^\nu\Xi_\nu$ with normalization $\alpha_\nu$.

To combine these encodings, set $\alpha_{\text{bulk}}=\sum\limits_{\nu\in\Lambda}\alpha_\nu$. On a selector register with $m_{\text{bulk}}=\lceil\log_2|\Lambda|\rceil$ qubits, assign each $\nu\in\Lambda$ a distinct basis state $|\nu\rangle$ and choose a unitary satisfying
\begin{equation*}\label{eq:bulk-prepare}
    \operatorname{PREPARE}_{\text{bulk}}|0^{m_{\text{bulk}}}\rangle = \sum_{\nu\in\Lambda} \sqrt{\frac{\alpha_\nu}{\alpha_{\text{bulk}}}}\,|\nu\rangle.
\end{equation*}
Define
\begin{equation*}\label{eq:bulk-select}
    \operatorname{SELECT}_{\text{bulk}}= \sum_{\nu\in\Lambda}|\nu\rangle\langle\nu|\otimes U_\nu+\left( I_{2^{m_{\text{bulk}}}} - \sum_{\nu\in\Lambda} |\nu\rangle\langle\nu|\right)\otimes I_{2N},
\end{equation*}
where unused selector labels apply the identity.

Only the active offsets in $\Lambda$ are assigned consecutive selector labels, using $\lceil\log_2|\Lambda|\rceil$ selector qubits; this relabeling leaves the encoded block and normalization unchanged.

With the registers ordered as selector, amplitude ancilla, and system, define
\begin{equation*}
    U_{\text{bulk}} = (\operatorname{PREPARE}_{\text{bulk}}^\dagger\otimes I_{2N}) \operatorname{SELECT}_{\text{bulk}} (\operatorname{PREPARE}_{\text{bulk}}\otimes I_{2N}).
\end{equation*}
By the linear-combination rule for block encodings \cite{Gilyen2019} and \cref{eq:diagonal-decomp}, $U_{\text{bulk}}$ satisfies
\begin{equation*}
    (\langle0^{a_{\text{bulk}}}|\otimes I_N) U_{\text{bulk}} (|0^{a_{\text{bulk}}}\rangle\otimes I_N)= \sum_{\nu\in\Lambda} \frac{\alpha_\nu}{\alpha_{\text{bulk}}} \frac{\Pi^\nu\Xi_\nu}{\alpha_\nu}= \frac{A_{\text{bulk}}}{\alpha_{\text{bulk}}},
\end{equation*}
where $a_{\text{bulk}}=m_{\text{bulk}}+1$ counts the selector qubits and the amplitude ancilla.

\subsubsection{Boundary matrix encoding}
Each boundary condition contributes one row of $A_{\text{BC}}$, so $A_{\text{BC}}$ is a sum of $s$ rank-one matrices. We write each rank-one matrix as a scaled average of two unitaries and combine them by an LCU.

For $i=1,\ldots,s$, let $q_i=N-s+i-1$ and $|r_i\rangle=\sum\limits_{k=0}^{N-1}\mathcal B_i[P_k^{(\alpha,\beta)}]|k\rangle$, then
\begin{equation*}\label{eq:boundary-rank-one}
    A_{\text{BC}} = \sum_{i=1}^{s}|q_i\rangle\langle r_i|.
\end{equation*}
Write $q_i=\sum\limits_{t=0}^{n-1}q_{i,t}2^t$ with $q_{i,t}\in\{0,1\}$, and let
\begin{equation*}
U_{q_i}= X^{q_{i,n-1}}\otimes\cdots\otimes X^{q_{i,0}}, \quad
X=
\begin{pmatrix}
0&1\\
1&0
\end{pmatrix},
\end{equation*}
then $U_{q_i}|0^n\rangle=|q_i\rangle$.

For each nonzero row, we have the normalized state $|\hat{r}_i\rangle=|r_i\rangle/\|r_i\|_2$. If $|\hat r_i\rangle\ne|0^n\rangle$, denote
\begin{equation*}
    U_{r_i}=I_N-2|v_i\rangle\langle v_i|, \quad |v_i\rangle=\frac{|0^n\rangle-|\hat r_i\rangle}{\bigl\||0^n\rangle-|\hat r_i\rangle\bigr\|_2}.
\end{equation*}
Otherwise, set $U_{r_i}=I_N$. For the real boundary coefficients considered here, this Householder reflection satisfies $U_{r_i}|0^n\rangle=|\hat r_i\rangle$.

\begin{figure}[t]
\centering
\small
\begin{quantikz}[row sep=0.35cm,column sep=0.45cm]
\lstick{$|0\rangle$}
  & \qw
  & \gate{H}
  & \qw
  & \ctrl{1}
  & \qw
  & \gate{H}
  & \qw \\
\lstick{$|\psi\rangle$}
  & \qwbundle{n}
  & \qw
  & \gate{U_{r_i}^{\dagger}}
  & \gate{\mathcal R_0}
  & \gate{U_{q_i}}
  & \qw
  & \qw
\end{quantikz}

\caption{Circuit encoding the normalized boundary row $|q_i\rangle\langle\hat r_i|$ for a fixed index $i$ with $\|r_i\|_2>0$. The upper wire is the branch qubit, and the lower wire is the $n$-qubit system register. The system undergoes $V_{i,0}=U_{q_i}U_{r_i}^{\dagger}$ when the branch qubit is $|0\rangle$ and $V_{i,1}=U_{q_i}\mathcal R_0U_{r_i}^{\dagger}$ when it is $|1\rangle$. The two Hadamard gates are the branch-qubit components of $\operatorname{PREPARE}_{\mathrm{BC}}$ and its inverse, so projecting the branch qubit onto $|0\rangle$ gives $(V_{i,0}+V_{i,1})/2=|q_i\rangle\langle\hat r_i|$.}
\label{fig:boundary-row-circuit}
\end{figure}
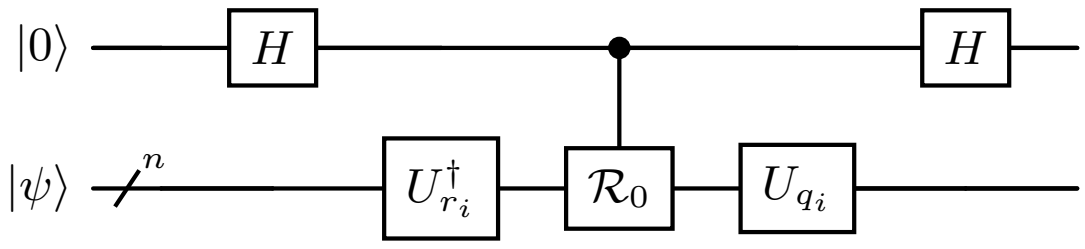

Define the reflection $\mathcal{R}_0=2|0^n\rangle\langle0^n|-I_N$ and let $V_{i,0}=U_{q_i}U_{r_i}^{\dagger}$ and $V_{i,1}=U_{q_i}\mathcal R_0U_{r_i}^{\dagger}$, then
\begin{equation*}\label{eq:boundary-two-unitary}
    \frac{V_{i,0}+V_{i,1}}{2} = U_{q_i}|0^n\rangle\langle0^n|U_{r_i}^{\dagger}=|q_i\rangle\langle\hat r_i|.
\end{equation*}
Thus
\begin{equation*}\label{eq:boundary-lcu-decomposition}
    A_{\text{BC}} = \sum_{i:\|r_i\|_2>0} \frac{\|r_i\|_2}{2}\left(V_{i,0}+V_{i,1}\right).
\end{equation*}
Set $\alpha_{\text{BC}}=\sum\limits_{i=1}^{s}\|r_i\|_2$. Use an $m_{\text{BC}}$-qubit row selector, where $m_{\text{BC}}=\lceil\log_2s\rceil$, and one branch qubit. Choose a state-preparation unitary satisfying
\begin{equation*}\label{eq:boundary-prepare}
\operatorname{PREPARE}_{\text{BC}}
\bigl(|0^{m_{\text{BC}}}\rangle\otimes|0\rangle\bigr) =
\left(\sum_{i:\|r_i\|_2>0}\sqrt{\frac{\|r_i\|_2}{\alpha_{\text{BC}}}}\,|i-1\rangle\right)\otimes|+\rangle,
\end{equation*}
where $|+\rangle=\dfrac{|0\rangle+|1\rangle}{\sqrt2}$. Define the controlled unitary
\begin{equation*}\label{eq:boundary-select}
\begin{aligned}
\operatorname{SELECT}_{\text{BC}}
={}&
\sum_{i:\|r_i\|_2>0}
|i-1\rangle\langle i-1|
\otimes
\left(
|0\rangle\langle0|\otimes V_{i,0}
+
|1\rangle\langle1|\otimes V_{i,1}
\right)\\
&+
\left(
I_{2^{m_{\text{BC}}}}
-
\sum_{i:\|r_i\|_2>0}|i-1\rangle\langle i-1|
\right)\otimes I_{2N},
\end{aligned}
\end{equation*}
where labels of zero rows and unused labels apply the identity. The branch qubit selects $V_{i,0}$ or $V_{i,1}$ by controlling $\mathcal R_0$, as shown for a single row in \cref{fig:boundary-row-circuit}.

In the register order row selector, branch qubit, and system, define
\begin{equation*}\label{eq:boundary-unitary}
    U_{\text{BC}}=(\operatorname{PREPARE}_{\text{BC}}^\dagger\otimes I_N)\operatorname{SELECT}_{\text{BC}}(\operatorname{PREPARE}_{\text{BC}}\otimes I_N).
\end{equation*}
With $a_{\text{BC}}=m_{\text{BC}}+1$, the same LCU construction gives
\begin{equation*}\label{eq:boundary-leading-block}
    (\langle0^{a_{\text{BC}}}|\otimes I_N)U_{\text{BC}}(|0^{a_{\text{BC}}}\rangle\otimes I_N)=\sum_{i:\|r_i\|_2>0}\frac{\|r_i\|_2}{2\alpha_{\text{BC}}}\left(V_{i,0}+V_{i,1}\right)=\frac{A_{\text{BC}}}{\alpha_{\text{BC}}}.
\end{equation*}

\subsubsection{Assembly of the tau matrix}
\label{subsec:tau-assembly}
It remains to combine $U_{\text{bulk}}$ and $U_{\text{BC}}$ into an encoding of $A_\tau=A_{\text{bulk}}+A_{\text{BC}}$ by a two-term LCU. With $a_{\text{bulk}}=m_{\text{bulk}}+1$ and $a_{\text{BC}}=m_{\text{BC}}+1$, set
\begin{equation*}
a_\tau=1+\max\{a_{\text{bulk}},a_{\text{BC}}\},\quad\alpha_\tau=\alpha_{\text{bulk}}+\alpha_{\text{BC}}.
\end{equation*}
Pad the encodings to use $a_\tau-1$ ancillary qubits that
\begin{equation*}
\widetilde U_{\text{bulk}}= I_{2^{a_\tau-1-a_{\text{bulk}}}}\otimes U_{\text{bulk}},
\quad
\widetilde U_{\text{BC}}= I_{2^{a_\tau-1-a_{\text{BC}}}}\otimes U_{\text{BC}}.
\end{equation*}
Both unitaries now act on the same ancillary and system registers, with their top-left blocks unchanged. On one additional selector qubit, choose a unitary satisfying
\begin{equation*}
    \operatorname{PREPARE}_\tau|0\rangle=\sqrt{\frac{\alpha_{\text{bulk}}}{\alpha_\tau}}\,|0\rangle + \sqrt{\frac{\alpha_{\text{BC}}}{\alpha_\tau}}\,|1\rangle,
\end{equation*}
and define
\begin{equation*}
    \operatorname{SELECT}_\tau = |0\rangle\langle0|\otimes\widetilde U_{\text{bulk}} + |1\rangle\langle1|\otimes\widetilde U_{\text{BC}}.
\end{equation*}
The full tau encoding is
\begin{equation*}\label{eq:tau-unitary}
    U_\tau = (\operatorname{PREPARE}_\tau^\dagger\otimes I_{2^{a_\tau-1}N}) \operatorname{SELECT}_\tau (\operatorname{PREPARE}_\tau\otimes I_{2^{a_\tau-1}N}),
\end{equation*}
which satisfies
\begin{equation*}\label{eq:tau-leading-block}
    (\langle0^{a_\tau}|\otimes I_N) U_\tau (|0^{a_\tau}\rangle\otimes I_N)= \frac{\alpha_{\text{bulk}}}{\alpha_\tau}\frac{A_{\text{bulk}}}{\alpha_{\text{bulk}}} + \frac{\alpha_{\text{BC}}}{\alpha_\tau} \frac{A_{\text{BC}}}{\alpha_{\text{BC}}} = \frac{A_\tau}{\alpha_\tau}.
\end{equation*}

\begin{remark}\label[remark]{rem:independent-circuits}
The functionals $\mathcal B_i$ enter only through $U_{\text{BC}}$ and $\alpha_{\text{BC}}$, and the data $g_i$ only through $b_\tau$. The operator $\mathcal L$ enters only through $U_{\text{bulk}}$ and $\alpha_{\text{bulk}}$, apart from its order $s$. The boundary conditions and the operator can therefore be changed independently, and only $\operatorname{PREPARE}_\tau$ depends on both. A compiled bulk circuit can be reused with other boundary conditions, and a compiled boundary circuit with other operators of the same order.
\end{remark}

\subsection{Multidimensional construction}
\label{subsec:multidim-construction}
We construct the encoding of $A_\tau^{(d)}$ from its one-dimensional factors, using the tensor-product representations defined above. For simplicity of notation, we use the same truncation size $N=2^n$ on each axis, requiring $dn$ system qubits.
The construction extends directly to axis-dependent sizes $N_i=2^{n_i}$. 

For the bulk contribution, the one-dimensional banded construction gives a block encoding $U_{p,i}$ of each factor $L_{p,i,N}$ that
\begin{equation*}
    (\langle0^{a_{p,i}}|\otimes I_N) U_{p,i} (|0^{a_{p,i}}\rangle\otimes I_N) = \frac{L_{p,i,N}}{\alpha_{p,i}},
\end{equation*}
where $a_{p,i}=\lceil\log_2|\Lambda_{p,i}|\rceil+1$ with $\Lambda_{p,i}$ the set of offsets of $L_{p,i,N}$ nonzero diagonals and $\alpha_{p,i}$ is the sum of the maximum absolute entries on these diagonals.

\begin{figure}[t]
\centering
\small

\textbf{(a) Axis $i$ of the bulk circuit}
\par\medskip
\begin{quantikz}[row sep=0.22cm,column sep=0.45cm]
\lstick{$|0^{a_{p,i}}\rangle$}
  & \qwbundle{a_{p,i}}
  & \gate[wires=2]{U_{p,i}} & \qw & \qw \\
\lstick{system $i$}
  & \qwbundle{n}
  & & \gate[wires=2]{U_{P,i}} & \qw \\
\lstick{$|0\rangle$}
  & \qw & \qw & & \qw
\end{quantikz}

\par\bigskip
\textbf{(b) Three-dimensional boundary encoding}
\par\medskip
\resizebox{\linewidth}{!}{%
\begin{quantikz}[row sep=0.22cm,column sep=0.23cm]
\lstick{$|0\rangle$}
  & \qw
  & \gate[wires=2]{\operatorname{PREPARE}_{\text{BC}}^{(3)}}
  & \ctrl{1} & \ctrl{1} & \qw
  & \octrl{1} & \octrl{1} & \qw
  & \octrl{1}
  & \ctrl{1} & \octrl{1}
  & \gate[wires=2]{(\operatorname{PREPARE}_{\text{BC}}^{(3)})^\dagger}
  & \qw \\
\lstick{$|0\rangle$}
  & \qw &
  & \octrl{6} & \octrl{1} & \qw
  & \ctrl{4} & \ctrl{1} & \qw
  & \octrl{2}
  & \octrl{1} & \ctrl{1}
  & & \qw \\
\lstick{$|0\rangle$}
  & \qw & \qw
  & \qw & \targ{} & \ctrl{3}
  & \qw & \targ{} & \ctrl{1}
  & \qw
  & \targ{} & \targ{}
  & \qw & \qw \\
\lstick{$|0^{a_{\text{BC},1}}\rangle$}
  & \qwbundle{a_{\mathrm{BC},1}} & \qw
  & \qw & \qw & \qw
  & \qw & \qw & \gate[wires=2]{U_{P,1}}
  & \gate[wires=2]{U_{\text{BC},1}}
  & \qw & \qw & \qw & \qw \\
\lstick{system 1}
  & \qwbundle{n} & \qw
  & \qw & \qw & \qw
  & \qw & \qw &
  &
  & \qw & \qw & \qw & \qw \\[0.15cm]
\lstick{$|0^{a_{\text{BC},2}}\rangle$}
  & \qwbundle{a_{\mathrm{BC},2}} & \qw
  & \qw & \qw & \gate[wires=2]{U_{P,2}}
  & \gate[wires=2]{U_{\text{BC},2}} & \qw & \qw
  & \qw
  & \qw & \qw & \qw & \qw \\
\lstick{system 2}
  & \qwbundle{n} & \qw
  & \qw & \qw &
  & & \qw & \qw
  & \qw
  & \qw & \qw & \qw & \qw \\[0.15cm]
\lstick{$|0^{a_{\text{BC},3}}\rangle$}
  & \qwbundle{a_{\mathrm{BC},3}} & \qw
  & \gate[wires=2]{U_{\text{BC},3}} & \qw & \qw
  & \qw & \qw & \qw
  & \qw
  & \qw & \qw & \qw & \qw \\
\lstick{system 3}
  & \qwbundle{n} & \qw
  & & \qw & \qw
  & \qw & \qw & \qw
  & \qw
  & \qw & \qw & \qw & \qw
\end{quantikz}%
}

\caption{Multidimensional block encoding.
(a) The selected term applies $U_{p,i}$ on axis $i$; after the LCU over the terms, $U_{P,i}$ acts once on that axis with its own ancillary qubit.
(b) For $d=3$, the two selector qubits choose the axis ($00$, $01$, $10$ for axes $1$, $2$, $3$; $11$ is unused), and open and filled controls test $0$ and $1$. The work qubit (third wire) records whether the selected axis exceeds the current one, so each $U_{P,i}$ is applied once; the last two Toffoli gates reset it. Each $U_{P,i}$ uses one qubit of the register of axis $i$; the registers are drawn separately, and \cref{prop:multidim-encoding} counts them in one common register.}
\label{fig:multidimensional-circuits}
\end{figure}
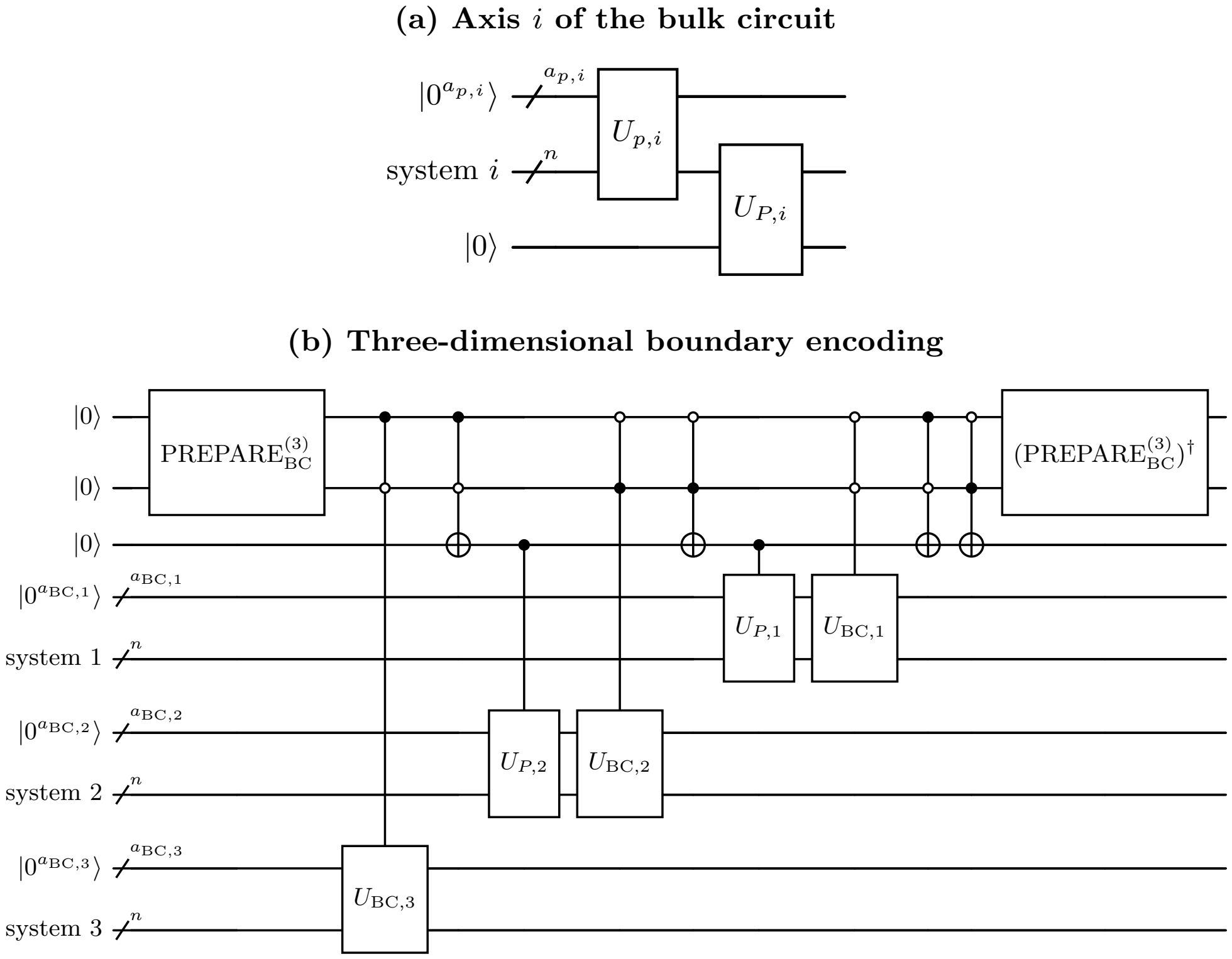

The row projector $P_{\text{bulk},i}$ admits a normalization-one encoding using one ancillary qubit that
\begin{equation*}\label{eq:projector-encoding}
    U_{P,i}= I_2\otimes P_{\text{bulk},i} + X\otimes(I_N-P_{\text{bulk},i}).
\end{equation*}
Taking the tensor product of $U_{p,i}$ over the axes gives a unitary $U_{\text{bulk},p}^{(d)}$ that block encodes $\bigotimes\limits_{i=1}^{d}L_{p,i,N}$ with normalization $\prod\limits_{i=1}^{d}\alpha_{p,i}$. Combine these tensor-product circuits by LCU over $p$, padding their ancillary registers with identities where necessary. Then apply $\bigotimes\limits_{i=1}^{d}U_{P,i}$ once, using separate projector ancillas (\cref{fig:multidimensional-circuits}(a)); this layer implements the row restriction in \cref{eq:multidim-bulk}.

Set $\alpha_{\text{bulk}}^{(d)} = \sum\limits_{p=1}^{n_{\text{sep}}} \prod\limits_{i=1}^{d}\alpha_{p,i}$. Writing $a_{\text{bulk}}^{(d)}$ for the total number of encoding ancillas, the resulting unitary satisfies
\begin{equation*}\label{eq:multidim-bulk-encoding}
    (\langle0^{a_{\text{bulk}}^{(d)}}|\otimes I_{N^d}) U_{\text{bulk}}^{(d)}(|0^{a_{\text{bulk}}^{(d)}}\rangle\otimes I_{N^d}) = \frac{A_{\text{bulk}}^{(d)}}{\alpha_{\text{bulk}}^{(d)}}.
\end{equation*}

For the boundary contribution, the one-dimensional boundary construction gives a block encoding $U_{\text{BC},i}$ of $A_{\text{BC},i}$ on each axis $i$, with $a_{\text{BC},i}=\lceil\log_2s_i\rceil+1$ ancillary qubits and normalization
\begin{equation*}
    \alpha_{\text{BC},i}= \sum_{j=1}^{s_i}\|r_{i,j}\|_2, \quad |r_{i,j}\rangle = \sum_{k=0}^{N-1}\mathcal B_{i,j}[P_k^{(\alpha_i,\beta_i)}]|k\rangle.
\end{equation*}
The term of axis $i$ in \cref{eq:multidim-boundary-matrix} is encoded by $U_{\text{BC},i}$ on axis $i$, $U_{P,i'}$ on the axes $i'<i$, and identities on the axes $i'>i$. Set $\alpha_{\text{BC}}^{(d)}=\sum\limits_{i=1}^{d}\alpha_{\text{BC},i}$ and combine these terms by LCU over the axes. In the terms with $i>i'$, nothing else acts on axis $i'$ or on the ancillary qubit of $U_{P,i'}$. Each $U_{P,i'}$ is therefore applied once, controlled on the selected axis being larger than $i'$. For $i=d,\ldots,2$ in turn, apply $U_{\text{BC},i}$ controlled on the selector being $i$, flip a work qubit under the same control, and then apply $U_{P,i-1}$ controlled on the work qubit. Finally, apply $U_{\text{BC},1}$ controlled on the selector being $1$ and reset the work qubit. \Cref{fig:multidimensional-circuits}(b) shows the circuit for $d=3$.

Writing $a_{\text{BC}}^{(d)}$ for its number of encoding ancillas, the resulting unitary satisfies
\begin{equation*}\label{eq:multidim-boundary-encoding}
    (\langle0^{a_{\text{BC}}^{(d)}}|\otimes I_{N^d}) U_{\text{BC}}^{(d)} (|0^{a_{\text{BC}}^{(d)}}\rangle\otimes I_{N^d}) = \frac{A_{\text{BC}}^{(d)}}{\alpha_{\text{BC}}^{(d)}}.
\end{equation*}

Finally, combine $U_{\text{bulk}}^{(d)}$ and $U_{\text{BC}}^{(d)}$ by the two-term LCU of \cref{subsec:tau-assembly}, padding both to a common ancillary register. This gives $U_\tau^{(d)}$. As in \cref{rem:independent-circuits}, the boundary conditions enter only through $U_{\text{BC}}^{(d)}$ and $\alpha_{\text{BC}}^{(d)}$, and the operator, apart from the orders $s_i$, only through $U_{\text{bulk}}^{(d)}$ and $\alpha_{\text{bulk}}^{(d)}$.

\begin{proposition}[Block encoding of the tau matrix]\label{prop:multidim-encoding}
For $N=2^n$ and $d\ge2$, the unitary $U_\tau^{(d)}$ above satisfies
\begin{equation*}\label{eq:multidim-tau-encoding}
(\langle0^{a_\tau^{(d)}}|\otimes I_{N^d})\,U_\tau^{(d)}\,(|0^{a_\tau^{(d)}}\rangle\otimes I_{N^d})=\frac{A_\tau^{(d)}}{\alpha_\tau^{(d)}},\qquad
\alpha_\tau^{(d)}=\sum_{p=1}^{n_{\textup{sep}}}\prod_{i=1}^{d}\alpha_{p,i}+\sum_{i=1}^{d}\alpha_{\textup{BC},i},
\end{equation*}
with $a_\tau^{(d)}=1+\max\{a_{\textup{bulk}}^{(d)},a_{\textup{BC}}^{(d)}\}$ encoding ancillas, where
\begin{equation*}
a_{\textup{bulk}}^{(d)}=\lceil\log_2n_{\textup{sep}}\rceil+\max_{p}\sum_{i=1}^{d}a_{p,i}+d,\qquad
a_{\textup{BC}}^{(d)}=\lceil\log_2d\rceil+\max_{1\le i\le d}\,(i-1+a_{\textup{BC},i}).
\end{equation*}
The boundary part applies each $U_{P,i}$, $i<d$, once; the comparisons with the selected axis are accumulated in one work qubit, which is returned to $|0\rangle$. In particular, $a_\tau^{(d)}=\mathcal O(d+\log_2n_{\textup{sep}})$, independently of $N$.
\end{proposition}

\begin{proof}
The bulk part follows by taking tensor products and applying the linear-combination and product rules for block encodings \cite{Gilyen2019}: after padding, the tensor terms use $\max\limits_p\sum\limits_ia_{p,i}$ ancillas, the term selector $\lceil\log_2n_{\text{sep}}\rceil$, and the projector layer $d$. In the boundary part, branch $i$ uses the projector ancillas of the axes $i'<i$ and the register of $U_{\text{BC},i}$. Since the projector ancilla of axis $i'$ is used only in branches $i>i'$, these can occupy the first $i-1+a_{\text{BC},i}$ qubits of one common register; adding the $\lceil\log_2d\rceil$ selector qubits gives $a_{\text{BC}}^{(d)}$. The projector layers implement the row restrictions in \cref{eq:multidim-bulk,eq:multidim-boundary-matrix}, and the two-term LCU adds one selector qubit. The bound on $a_\tau^{(d)}$ follows since $a_{p,i}$ and $a_{\text{BC},i}$ do not depend on $N$.
\end{proof}

\subsection{Block encoding of the Laplacian}\label{subsec:Laplacian}
The Laplacian $\Delta=\sum\limits_{i=1}^{d}\partial_{x_i}^2$ is a common and fundamental differential operator in PDEs. Its tensor structure allows the conversion circuits to be applied once on all axes, followed by a controlled correction on the selected axis. This reduces the controlled operations required by the generic construction of \cref{subsec:multidim-construction}.

For the Laplacian, the bulk matrix \cref{eq:multidim-bulk} becomes
\begin{equation*}\label{eq:laplacian-bulk}
    A_{\text{bulk}}^{(d)} =\sum_{i=1}^{d}\left(\bigotimes_{i'<i}P_{\text{bulk},i'}C_{0\to2}^{(i')}\right)\otimes\left(P_{\text{bulk},i}\mathcal D_2^{(\alpha_i,\beta_i)}\right)\otimes\left(\bigotimes_{i'>i}P_{\text{bulk},i'}C_{0\to2}^{(i')}\right).
\end{equation*}
The one-dimensional banded construction gives block encodings $U_{C,i}$ and $U_{\mathcal D_2,i}$ of $C_{0\to2}^{(i)}$ and $\mathcal D_2^{(\alpha_i,\beta_i)}$, with normalizations $\alpha_{C,i}$ and $\alpha_{\mathcal D_2,i}$, respectively. On each axis, pad these two unitaries with identity factors to use the same ancillary register.

Define the shared conversion circuit $U_C^{(d)}=\bigotimes\limits_{i=1}^{d}U_{C,i}$. For each axis $i$, let $U_{\text{corr},i}$ act as $U_{\mathcal D_2,i}U_{C,i}^{\dagger}$ on the ancillary and system registers of axis $i$, and as the identity on all other axes. Then
\begin{equation*}\label{eq:laplacian-unitary-factorization}
    U_{\text{corr},i}U_C^{(d)} = \left(\bigotimes_{i'<i}U_{C,i'}\right) \otimes U_{\mathcal D_2,i}\otimes \left(\bigotimes_{i'>i}U_{C,i'}\right).
\end{equation*}
The right-hand side is the tensor-product circuit of the $i$th term in the generic construction.

Set $\alpha_{\text{bulk}}^{(d)}=\sum\limits_{i=1}^{d}\alpha_{\mathcal D_2,i}\prod\limits_{i'\ne i}\alpha_{C,i'}$. On a selector register with $m_{\text{bulk}}^{(d)}=\lceil\log_2 d\rceil$ qubits, choose a unitary satisfying
\begin{equation*}
    \operatorname{PREPARE}_{\text{bulk}}^{(d)}|0^{m_{\text{bulk}}^{(d)}}\rangle =\sum_{i=1}^{d}\sqrt{\frac{\alpha_{\mathcal D_2,i}\prod_{i'\ne i}\alpha_{C,i'}}{\alpha_{\text{bulk}}^{(d)}}}\,|i-1\rangle.
\end{equation*}
Define $\operatorname{SELECT}_{\text{bulk}}^{(d)}$ by
\begin{equation*}
    \operatorname{SELECT}_{\text{bulk}}^{(d)}\bigl(|i-1\rangle\otimes|\psi\rangle\bigr)=|i-1\rangle\otimes U_{\text{corr},i}|\psi\rangle,\quad 1\le i\le d,
\end{equation*}
where $|\psi\rangle$ is any state of the ancillary and system registers of all axes. The operator acts as the identity on unused selector labels.

The bulk circuit consists of four steps:
\begin{enumerate}
\item Apply $\operatorname{PREPARE}_{\text{bulk}}^{(d)}$ to the selector.
\item Apply the shared conversion circuit $U_C^{(d)}$.
\item Apply $\operatorname{SELECT}_{\text{bulk}}^{(d)}$, which applies the correction $U_{\text{corr},i}$ on the selected axis.
\item Apply $\bigotimes\limits_{i=1}^{d}U_{P,i}$ using separate projector ancillas, and uncompute the selector with $(\operatorname{PREPARE}_{\text{bulk}}^{(d)})^\dagger$.
\end{enumerate}
The resulting unitary $U_{\text{bulk}}^{(d)}$ block encodes $A_{\text{bulk}}^{(d)}$ with normalization $\alpha_{\text{bulk}}^{(d)}$.

We call this bulk encoding the shared encoding, since the conversion circuits are shared by all $d$ terms. The bulk encoding of \cref{subsec:multidim-construction} is called the generic encoding. For the Laplacian, the two encodings have the same normalization. The shared encoding uses
\begin{equation*}
    a_{\text{bulk}}^{(d)}=\lceil\log_2d\rceil+\sum_{i=1}^{d}\max\{a_{C,i},a_{\mathcal D_2,i}\}+d
\end{equation*}
encoding ancillas, where $a_{C,i}$ and $a_{\mathcal D_2,i}$ are the ancilla counts of $U_{C,i}$ and $U_{\mathcal D_2,i}$. The boundary encoding and the final two-term LCU assembly of $U_\tau^{(d)}$ remain unchanged. Hence \cref{prop:multidim-encoding} holds with this value of $a_{\text{bulk}}^{(d)}$.

\begin{remark}\label{rem:shared-beyond-laplacian}
The shared encoding applies whenever every tensor term differs from $C_{0\to s_1}^{(1)}\otimes\cdots\otimes C_{0\to s_d}^{(d)}$ on a single axis, with the corresponding one-axis factor in place of $\mathcal D_2^{(\alpha_i,\beta_i)}$. An example is $-\sum\limits_{i=1}^{d}\partial_{x_i}\bigl(\rho_i(x_i)\partial_{x_i}u\bigr)$ with polynomial coefficients $\rho_i$.
\end{remark}

\section{Complexity analysis}
\label{sec:complexity}
We first analyze the gate complexity of the block encodings. We then examine how normalization and conditioning affect the query complexity of solving the linear system \cref{eq:multidim-system}.

\subsection{Gate complexity}
\label{subsec:gate-complexity}
We analyze the number of elementary gates required for one application of the block encodings constructed above. The one-dimensional construction, the multidimensional construction, and the Laplacian are treated in turn, followed by a summary. We take arbitrary single-qubit rotations and CNOT gates as elementary gates. Work qubits are returned to $|0\rangle$ after use and are not counted as encoding ancillas. A multicontrolled $X$ gate with $m$ controls requires $\mathcal O(m)$ elementary gates and one work qubit \cite{Barenco1995}.

\subsubsection{One-dimensional construction}
For the one-dimensional bulk encoding, each $O_{\text{val}}^{(\nu)}$ applies a rotation selected by the $n$-qubit system register. With the rotation angles precomputed classically, a uniformly controlled rotation decomposition requires $\mathcal O(N)$ elementary gates \cite{MottonenEtAl2005}. The cyclic shift $\Pi^\nu$ can be implemented by reversible addition modulo $N$ \cite{Cuccaro2004}, using $\mathcal O(\log_2 N)$ gates and clean work qubits that are restored to zero. Thus each $U_\nu$ requires $\mathcal O(N)$ gates.

The operator $\operatorname{PREPARE}_{\text{bulk}}$ and its inverse each require $\mathcal O(2^{m_{\text{bulk}}})$ gates for a general $m_{\text{bulk}}$-qubit state \cite{MottonenEtAl2005}. To implement $\operatorname{SELECT}_{\text{bulk}}$, we compute the equality test for each selector label into a work qubit, apply the corresponding $U_\nu$ controlled on that qubit, and uncompute the test. The equality tests require $\mathcal O(|\Lambda|m_{\text{bulk}})$ gates in total, and the controlled applications of the $U_\nu$ require $\mathcal O(|\Lambda|N)$ gates.

Combining these costs, one application of $U_{\text{bulk}}$ requires
\begin{equation*}\label{eq:bulk-gate-cost}
    \mathcal O\!\left(|\Lambda|N+2^{m_{\text{bulk}}}+|\Lambda|m_{\text{bulk}}\right) = \mathcal O(|\Lambda|N)
\end{equation*}
elementary gates, since $2^{m_{\text{bulk}}}<2|\Lambda|$ and $m_{\text{bulk}}\le n+1$.

For the boundary encoding, $U_{r_i}$ is implemented by conjugating the reflection $I_N-2|0^n\rangle\langle0^n|$ with a circuit preparing $|v_i\rangle$. The preparation and its inverse take $\mathcal O(N)$ gates \cite{MottonenEtAl2005} and the reflection takes $\mathcal O(n)$ gates, so $U_{r_i}$ and $U_{r_i}^\dagger$ each take $\mathcal O(N)$ gates. Since $|q_i\rangle$ is a computational-basis state, $U_{q_i}$ requires at most $n$ Pauli-$X$ gates. The controlled reflection $\mathcal R_0$ requires $\mathcal O(n)$ gates using clean work qubits to compute and uncompute the all-zero test. Thus the circuit for each boundary row in \cref{fig:boundary-row-circuit} requires $\mathcal O(N)$ elementary gates.

The operator $\operatorname{PREPARE}_{\text{BC}}$ and its inverse each require $\mathcal O(s)$ gates. As in the bulk construction, multiplexing the row circuits requires $\mathcal O(s\log_2 s)$ gates for the selector equality tests and $\mathcal O(sN)$ gates for the controlled row circuits. Consequently, one application of $U_{\text{BC}}$ requires
\begin{equation*}\label{eq:boundary-gate-cost}
    \mathcal O(sN+s\log_2 s) = \mathcal O(sN)
\end{equation*}
elementary gates.

The outer two-term LCU combines $U_{\text{bulk}}$ and $U_{\text{BC}}$ using one additional selector qubit. Its preparation and inverse require $\mathcal O(1)$ gates. Controlling each inner circuit increases its gate count by only a constant factor. Therefore, one application of $U_\tau$ requires $\mathcal O\!\left((|\Lambda|+s)N\right)$ elementary gates. The same asymptotic bound holds for $U_\tau^\dagger$ and the controlled version of $U_\tau$. The ancilla count $a_\tau$ excludes the work qubits used in the elementary gate decompositions.

\subsubsection{Multidimensional construction}

The one-dimensional analysis gives a gate count of $\mathcal O(|\Lambda_{p,i}|N)$ for $U_{p,i}$. Thus each tensor-product circuit $U_{\text{bulk},p}^{(d)}$ requires $\mathcal O\left(N\sum\limits_{i=1}^{d}|\Lambda_{p,i}|\right)$ gates. After the LCU over $p$, the projector encodings act once on all axes. Each $U_{P,i}$ requires $\mathcal O(\log_2 N)$ gates to test whether the system index satisfies $k_i<N-s_i$, giving $\mathcal O(d\log_2 N)$ gates for this layer.

For the LCU over $p$, the selector preparation and its inverse each require $\mathcal O(n_{\text{sep}})$ elementary gates. The equality tests on the selector add $\mathcal O(n_{\text{sep}}\log_2 n_{\text{sep}})$ gates beyond the controlled tensor-product circuits. Consequently, one application of $U_{\text{bulk}}^{(d)}$ requires
\begin{equation*}\label{eq:multidim-bulk-gate-cost}
    \mathcal O\!\left( N\sum_{p=1}^{n_{\text{sep}}}\sum_{i=1}^{d}|\Lambda_{p,i}| +n_{\text{sep}}\log_2 n_{\text{sep}} \right)
\end{equation*}
elementary gates. The $\mathcal O(d\log_2 N)$ gates of the projector layer are absorbed in the first term, since $|\Lambda_{p,i}|\ge1$.

For the boundary encoding, each $U_{\text{BC},i}$ requires $\mathcal O(s_iN)$ gates. Each projector encoding $U_{P,i}$ with $i<d$ is applied once, so the projector applications require $\mathcal O(d\log_2 N)$ gates in total. The axis-selector preparation, the equality tests, and the updates of the work qubit contribute $\mathcal O(d\log_2 d)$ gates. Hence one application of $U_{\text{BC}}^{(d)}$ requires
\begin{equation}\label{eq:multidim-boundary-gate-cost}
    \mathcal O\!\left(N\sum_{i=1}^{d}s_i+d\log_2 d\right)
\end{equation}
elementary gates. The $\mathcal O(d\log_2 N)$ gates of the projector applications are absorbed in the first term, since $s_i\ge1$.

The outer two-term LCU combines the bulk and boundary encodings with a constant-factor gate overhead. Therefore, one application of $U_\tau^{(d)}$ requires
\begin{equation}\label{eq:multidim-tau-gate-cost}
    \mathcal O\!\left(N\sum_{p=1}^{n_{\text{sep}}}\sum_{i=1}^{d}|\Lambda_{p,i}|+N\sum_{i=1}^{d}s_i+n_{\text{sep}}\log_2 n_{\text{sep}}+d\log_2 d\right)
\end{equation}
elementary gates. The same asymptotic bound holds for the adjoint and controlled versions.

\subsubsection{Laplacian operator}
For the Laplacian, each tensor term contains one second-derivative factor and $d-1$ conversion factors. The generic encoding compiles the $d$ tensor terms independently and therefore requires $\mathcal O(d^2N)$ elementary gates. In the shared encoding of \cref{subsec:Laplacian}, the conversion circuit $U_C^{(d)}$ first applies $U_{C,i}$ once on every axis. This layer requires $\mathcal O(dN)$ gates.

For each axis $i$, the correction $U_{\text{corr},i}$ applies $U_{C,i}^{\dagger}$ followed by $U_{\mathcal D_2,i}$. Each such correction requires $\mathcal O(N)$ gates, so the $d$ controlled corrections require $\mathcal O(dN)$ gates. The selector preparation and equality tests contribute $\mathcal O(d\log_2d)$ gates. Applying the bulk projector encodings on all axes adds $\mathcal O(d\log_2N)$ gates. Thus one application of the shared encoding requires
\begin{equation*}\label{eq:laplacian-bulk-gate-cost}
    \mathcal O(dN+d\log_2d)
\end{equation*}
elementary gates.

The boundary encoding and the outer two-term LCU remain unchanged. With $s_i=2$ on each axis, the boundary estimate \cref{eq:multidim-boundary-gate-cost} gives the same bound, which therefore holds for one application of $U_\tau^{(d)}$. The same asymptotic bound holds for the adjoint and controlled versions. The shared encoding leaves the normalization $\alpha_\tau^{(d)}$ unchanged.

Combining the estimates above, we obtain the following result.

\begin{proposition}[Gate complexity]\label{prop:gate-complexity}
One application of $U_\tau^{(d)}$, its adjoint, or its controlled version requires
\begin{equation*}
    \mathcal O\!\left(N\sum_{p=1}^{n_{\textup{sep}}}\sum_{i=1}^{d}|\Lambda_{p,i}|+N\sum_{i=1}^{d}s_i+n_{\textup{sep}}\log_2 n_{\textup{sep}}+d\log_2 d\right)
\end{equation*}
elementary gates. For the Laplacian, $n_{\textup{sep}}=d$ and this count is $\mathcal O(d^2N)$. The shared encoding reduces it to $\mathcal O(dN+d\log_2d)$.
\end{proposition}

The general bound is polynomial in $d$ whenever $n_{\text{sep}}$ is, and it is linear in $N$. The factor $N$ comes from loading the matrix entries: they vary along each diagonal, and the boundary rows are dense in general. The number of diagonals $|\Lambda_{p,i}|$ does not grow with $N$ by \cref{prop:banded-operator}. Other approaches depend more weakly on $N$. Finite-difference encodings use polylogarithmically many gates per call \cite{KharaziEtAl2025}, and transform-based solvers polylogarithmically many per solve \cite{FebriantoEtAl2026}. The factor $N$ is nevertheless small here: for analytic solutions, $N=\mathcal O(\log(1/\varepsilon))$ coefficients per axis reach accuracy $\varepsilon$ \cite{Trefethen2019ATAP}.

\subsection{Conditioning and query complexity}
\label{subsec:conditioning}
The query complexity of solving a nonsingular tau system depends on the effective condition number \cite{LapworthSunderhauf2025}
\begin{equation*}\label{eq:tau-effective-condition}
    \kappa_{\text{eff}}^{(d)}=\frac{\alpha_\tau^{(d)}}{\sigma_{\min}(A_\tau^{(d)})}.
\end{equation*}
We focus on the Laplacian, which appears in many PDEs, with identical fixed Jacobi parameters $\alpha,\beta>-1$ on all axes and two unscaled endpoint Dirichlet conditions per axis. We first estimate the normalization $\alpha_\tau^{(d)}$ from the encoding construction. We then give the number of calls for a given upper bound on $\kappa_{\text{eff}}^{(d)}$.

For the Laplacian, \cref{prop:multidim-encoding} gives $\alpha_\tau^{(d)} =d\,\alpha_{\mathcal D_2}\alpha_C^{d-1}+d\,\alpha_{\text{BC}}$ where $\alpha_{\mathcal D_2}$, $\alpha_C$, and $\alpha_{\text{BC}}$ are the common values of $\alpha_{\mathcal D_2,i}$, $\alpha_{C,i}$, and $\alpha_{\text{BC},i}$. For fixed Jacobi parameters, $\alpha_{\mathcal D_2}=(N+\alpha+\beta)(N+\alpha+\beta+1)/4=\mathcal O(N^2)$.

Each one-step conversion matrix has at most three nonzero diagonals with uniformly bounded entries. Their product $C_{0\to2}$ therefore has at most five nonzero diagonals with entries bounded independently of $N$. Since $\alpha_C$ is the sum of the maximum absolute entries on these diagonals, $\alpha_C\le c_C$ for some constant $c_C\ge1$ depending only on the fixed Jacobi parameters.

The endpoint identities $P_k^{(\alpha,\beta)}(1)=\binom{k+\alpha}{k}$ and $P_k^{(\alpha,\beta)}(-1)=(-1)^k\binom{k+\beta}{k}$ give
\begin{equation*}\label{eq:dirichlet-normalization}
    \alpha_{\text{BC}} = \left(\sum_{k=0}^{N-1}\binom{k+\alpha}{k}^{2}\right)^{1/2} + \left(\sum_{k=0}^{N-1}\binom{k+\beta}{k}^{2}\right)^{1/2}.
\end{equation*}
Using $\binom{k+t}{k}=\mathcal O(k^t)$ for fixed $t>-1$, we obtain
\begin{equation*}\label{eq:tau-normalization-growth}
    \alpha_\tau^{(d)} = \mathcal O\!\left(d\,c_C^{d-1}N^{\max\{2,\,\alpha+1/2,\,\beta+1/2\}}\right).
\end{equation*}
The implicit constant depends only on the fixed Jacobi parameters. In particular, for $\alpha=\beta=0$, $\alpha_{\text{BC}}=2\sqrt N$ and the exponent is $2$.

Given an upper bound $\kappa\ge\kappa_{\text{eff}}^{(d)}$, the quantum linear system algorithm of \cite{Costa2022} prepares the normalized discrete solution state to error $\delta\in(0,1/2)$ using $\mathcal O(\kappa\log(1/\delta))$ expected calls to $U_\tau^{(d)}$ and its adjoint.

Combining this number of calls with \cref{prop:gate-complexity}, the expected number of elementary gates used in calls to $U_\tau^{(d)}$ for the Laplacian is
\begin{equation*}\label{eq:tau-solve-gate-complexity}
    \mathcal O\!\left(\kappa\,(dN+d\log_2d)\log(1/\delta)\right).
\end{equation*}
This estimate does not include right-hand-side state preparation or classical output extraction. The algorithm also makes $\mathcal O(\kappa\log(1/\delta))$ calls to a unitary preparing the normalized $b_\tau^{(d)}$, and its output encodes $\hat u/\|\hat u\|_2$, which is not the normalized $u_N$ because the Jacobi polynomials are not orthonormal.

\begin{remark}[Conditioning]\label{rem:conditioning}
We do not give a general bound on $\kappa_{\text{eff}}^{(d)}$. It depends on the operator, the boundary conditions, and the dimension. In the representation used here it may grow with $d$, because the conversion factors on the non-differentiated axes multiply. For the homogeneous Dirichlet Laplacian, eliminating the boundary conditions and using an orthonormal basis gives a Kronecker-sum system whose condition number is bounded independently of $d$ \cite{WangChen2026}.
\end{remark}

\section{Numerical experiments}\label{sec:numerical}
We first test the accuracy of the classical tau method, then verify the encoded matrices and compare circuit resources. We also report effective condition numbers and an ideal solution-state simulation with a nonseparable right-hand side. The purpose is to verify the construction, so the problem sizes are kept small enough to simulate the circuits classically.

\subsection{Accuracy test}
We consider boundary value problems on $\Omega=[-1,1]^d$ for $d=1,2,3$ with manufactured solutions. The problems are chosen to cover local and nonlocal boundary conditions, nonhomogeneous data, and variable coefficients. We measure the relative $L^2$ error
\begin{equation*}
    \frac{\|u_N-u\|_{L^2(\Omega)}}{\|u\|_{L^2(\Omega)}}.
\end{equation*}

For $d=1$, we consider two problems. The first is the Dirichlet problem
\begin{equation*}
    \begin{cases}
        -u''(x)=f(x), & x\in(-1,1),\\
        u(-1)=u(1)=0,
    \end{cases}
\end{equation*}
with the exact solution $u(x)=\sin(\pi x)$, discretized with Legendre polynomials.

The second problem has a Neumann condition and an integral condition:
\begin{equation*}
    \begin{cases}
        -u''(x)=f(x), & x\in(-1,1),\\
        u'(-1)=g_1, \quad \int_{-1}^{1}u(x)\,dx=g_2,
    \end{cases}
\end{equation*}
where $f$, $g_1$, and $g_2$ are computed from the exact solution $u(x)=e^{x}\cos(\pi x/2)$. We use Legendre polynomials and Jacobi polynomials with parameters $(1,2)$.

\Cref{tab:accuracy-1d} lists the errors for $N=4,8,12,16$ coefficients. We observe spectral convergence for both problems, with and without the nonlocal condition.

\begin{table}[ht!]
\centering
\caption{Relative $L^2$ errors for $d=1$. The Jacobi parameters are $(1,2)$.}
\label{tab:accuracy-1d}
\small
\begin{tabular}{rccc}
\hline
 & Dirichlet & \multicolumn{2}{c}{Integral condition}\\
$N$ & Legendre & Legendre & Jacobi\\
\hline
4  & $1.91\times10^{-1}$ & $4.56\times10^{-1}$ & $7.57\times10^{-1}$\\
8  & $5.86\times10^{-4}$ & $2.48\times10^{-4}$ & $1.15\times10^{-3}$\\
12 & $2.63\times10^{-7}$ & $2.46\times10^{-7}$ & $1.51\times10^{-6}$\\
16 & $3.30\times10^{-11}$ & $9.46\times10^{-12}$ & $8.51\times10^{-11}$\\
\hline
\end{tabular}
\end{table}

For $d=2$, we consider two problems. The first is a mixed-derivative problem with nonhomogeneous Robin conditions:
\begin{equation*}
    \begin{cases}
        -\partial_{x_1}^2u-\partial_{x_1}\partial_{x_2}u-\partial_{x_2}^2u=f, & x\in(-1,1)^2,\\
        u-\partial_{x_i}u=g_{i,1}, & x_i=-1,\quad i=1,2,\\
        u+\partial_{x_i}u=g_{i,2}, & x_i=1,\quad i=1,2,
    \end{cases}
\end{equation*}
where $f$ and $g_{i,j}$ are computed from the exact solution $u(x_1,x_2)=(1+x_1+x_1^4)(2+2x_2+x_2^3)$. We test two basis choices: Legendre polynomials on both axes, and Jacobi polynomials with parameters $(1,2)$ on axis 1 and $(0,1)$ on axis 2. We take $N_i$ coefficients on axis $i$, with $(N_1,N_2)=(8,8)$, $(8,12)$, and $(12,8)$. The exact solution is representable at these sizes, so the tau solution is exact up to rounding. The relative errors are below $1.4\times10^{-14}$. The boundary residuals, sampled at 65 points on each edge, are below $8.7\times10^{-13}$.

The second problem has variable coefficients, with Dirichlet conditions on axis 1 and Robin conditions on axis 2:
\begin{equation}\label{eq:varcoef-problem}
    \begin{cases}
        -\partial_{x_1}\bigl((2+x_1)\partial_{x_1}u\bigr)-\partial_{x_2}\bigl((1+\tfrac12x_2^2)\partial_{x_2}u\bigr)=f, & x\in(-1,1)^2,\\
        u=g_{1,1}, & x_1=-1,\\
        u=g_{1,2}, & x_1=1,\\
        u-\partial_{x_2}u=g_{2,1}, & x_2=-1,\\
        u+\partial_{x_2}u=g_{2,2}, & x_2=1,
    \end{cases}
\end{equation}
where $f$ and $g_{i,j}$ are computed from the exact solution $u(x_1,x_2)=e^{x_1}\sin(\pi x_2/2+1)$. The coefficients enter through the multiplication matrices in \cref{eq:one-d-assembly}. We use the same two basis choices. \Cref{tab:accuracy-multid} lists the errors for $N=4,8,12,16$ coefficients per axis and shows spectral convergence.

\begin{table}[ht!]
\centering
\caption{Relative $L^2$ errors for the variable-coefficient problem ($d=2$) and the Robin problem ($d=3$), with $N$ coefficients per axis.}
\label{tab:accuracy-multid}
\small
\begin{tabular}{rcccc}
\hline
 & \multicolumn{2}{c}{$d=2$} & \multicolumn{2}{c}{$d=3$}\\
$N$ & Legendre & Jacobi & Legendre & Jacobi\\
\hline
4  & $1.52\times10^{-1}$ & $1.45\times10^{-1}$ & $3.58\times10^{-1}$ & $4.23\times10^{-1}$\\
8  & $1.09\times10^{-4}$ & $2.05\times10^{-4}$ & $3.52\times10^{-4}$ & $5.72\times10^{-4}$\\
12 & $9.03\times10^{-9}$ & $2.30\times10^{-8}$ & $1.90\times10^{-8}$ & $3.99\times10^{-8}$\\
16 & $1.55\times10^{-13}$ & $4.99\times10^{-13}$ & $7.71\times10^{-14}$ & $1.94\times10^{-13}$\\
\hline
\end{tabular}
\end{table}

For $d=3$, we consider the boundary value problem with homogeneous Robin conditions:
\begin{equation*}
    \begin{cases}
        -\Delta u=f, & x\in(-1,1)^3,\\
        u-\partial_{x_i}u=0, & x_i=-1,\quad i=1,2,3,\\
        u+\partial_{x_i}u=0, & x_i=1,\quad i=1,2,3,
    \end{cases}
\end{equation*}
where $f$ is computed from the exact solution $u(x)=\prod\limits_{i=1}^{3}h_{t_i}(x_i)$ with
\begin{equation*}
    h_t(x)=\frac{6-t^2-2tx+(t^2-2)x^2}{6-t^2}e^{tx},\qquad
    (t_1,t_2,t_3)=\left(\tfrac12,1,\tfrac32\right).
\end{equation*}
We test two basis choices: Legendre polynomials on all three axes, and Jacobi polynomials with parameters $(1,2)$, $(0,1)$, and $(1,1)$ on axes 1, 2, and 3, respectively. The errors in \cref{tab:accuracy-multid} again converge spectrally.

\subsection{Block-encoding verification}
\label{subsec:numerical-encoding}
We next verify that the circuits of \cref{sec:block_encoding} encode the tau matrices. We simulate the encoding circuits on the joint amplitudes of the system and ancillary registers. For each encoding circuit $U$ with normalization $\alpha$ and $a$ encoding ancillas, we recover
\begin{equation*}
    \hat A=\alpha(\langle0^a|\otimes I)U(|0^a\rangle\otimes I)
\end{equation*}
and compare it with the reference matrix $A$, which is assembled classically and independently of the circuit. The relative matrix error is $\|\hat A-A\|_F/\|A\|_F$. Bulk, boundary, and complete tau blocks are verified separately.

The one-dimensional tests cover the operators $-\partial_x^2$ and $-\partial_x^2+\partial_x+I$ in Legendre and Jacobi bases, and signed banded matrices. The boundary rows are tested at $N=8$ and $16$ for Dirichlet, Robin, Neumann, and integral conditions. All relative matrix errors are below $6\times10^{-16}$.

\Cref{tab:encoding-checks} lists the multidimensional tests, all with the generic encoding:
\begin{itemize}
\item Laplacian: $\Delta=\sum\limits_{i=1}^{d}\partial_{x_i}^2$ with Dirichlet conditions. The Jacobi case replaces the condition at $x_2=1$ by a Robin condition on $u+\partial_{x_2}u$.
\item Mixed derivative: $\Delta+\tfrac14\partial_{x_1}\partial_{x_2}$ with Dirichlet conditions.
\item Unequal sizes: $\Delta$ with Robin conditions on axis 1, and a Neumann and a Robin condition on axis 2.
\item Variable coefficients: the problem \cref{eq:varcoef-problem}.
\end{itemize}
The cases not labeled Legendre use Jacobi parameters $(1,2)$ on axis 1 and $(0,1)$ on axis 2, except $(0,0)$ on axis 2 in the mixed-derivative case. All relative errors are below $6\times10^{-16}$.

\begin{table}[ht!]
\centering
\caption{Relative Frobenius errors of the encoded blocks in the multidimensional tests. The ancilla column gives $a_\tau^{(d)}$ of \cref{prop:multidim-encoding}; each circuit also uses one work qubit.}
\label{tab:encoding-checks}
\small
\setlength{\tabcolsep}{3pt}
\begin{tabular}{lcccccc}
\hline
Case & $d$ & $(N_i)$ & Ancillas & Bulk & Boundary & Tau\\
\hline
Legendre Laplacian & 2 & $(4,4)$ & 7 & $2.78\times10^{-16}$ & $3.52\times10^{-16}$ & $4.71\times10^{-16}$\\
Jacobi Laplacian & 2 & $(4,4)$ & 8 & $2.76\times10^{-16}$ & $4.15\times10^{-16}$ & $3.88\times10^{-16}$\\
Legendre Laplacian & 3 & $(4,4,4)$ & 11 & $4.74\times10^{-16}$ & $5.15\times10^{-16}$ & $4.26\times10^{-16}$\\
Jacobi mixed derivative & 2 & $(4,4)$ & 10 & $1.69\times10^{-16}$ & $4.76\times10^{-16}$ & $4.31\times10^{-16}$\\
Unequal sizes & 2 & $(4,8)$ & 9 & $2.40\times10^{-16}$ & $4.29\times10^{-16}$ & $4.95\times10^{-16}$\\
Variable coefficients & 2 & $(4,4)$ & 10 & $3.64\times10^{-16}$ & $4.09\times10^{-16}$ & $4.26\times10^{-16}$\\
Variable coefficients & 2 & $(8,8)$ & 12 & $2.66\times10^{-16}$ & $2.78\times10^{-16}$ & $3.48\times10^{-16}$\\
\hline
\end{tabular}
\end{table}

For the Laplacian cases, we also verify the shared encoding of \cref{subsec:Laplacian}. Its bulk blocks have relative errors below $7\times10^{-16}$. Its complete tau blocks are checked for $d=2$, with errors below $6\times10^{-16}$. In all tests, the encoded blocks agree with the reference matrices to rounding error, which confirms the constructions of \cref{sec:block_encoding}.

\subsection{Gate counts}
\label{subsec:numerical-complexity}

We examine how the gate counts depend on the dimension $d$. Here, we choose the Laplacian with Legendre bases, the same $N$ on each axis, and Dirichlet boundary conditions. We compare the gate counts of the generic and shared bulk encodings. The counts refer to one application of the encoding and are obtained by generating the circuits without statevector simulation. Elementary-gate complexity is analyzed in \cref{sec:complexity}.

\begin{figure}[ht!]
\centering
\begin{minipage}{0.45\textwidth}
\centering
\includegraphics[width=\linewidth]
{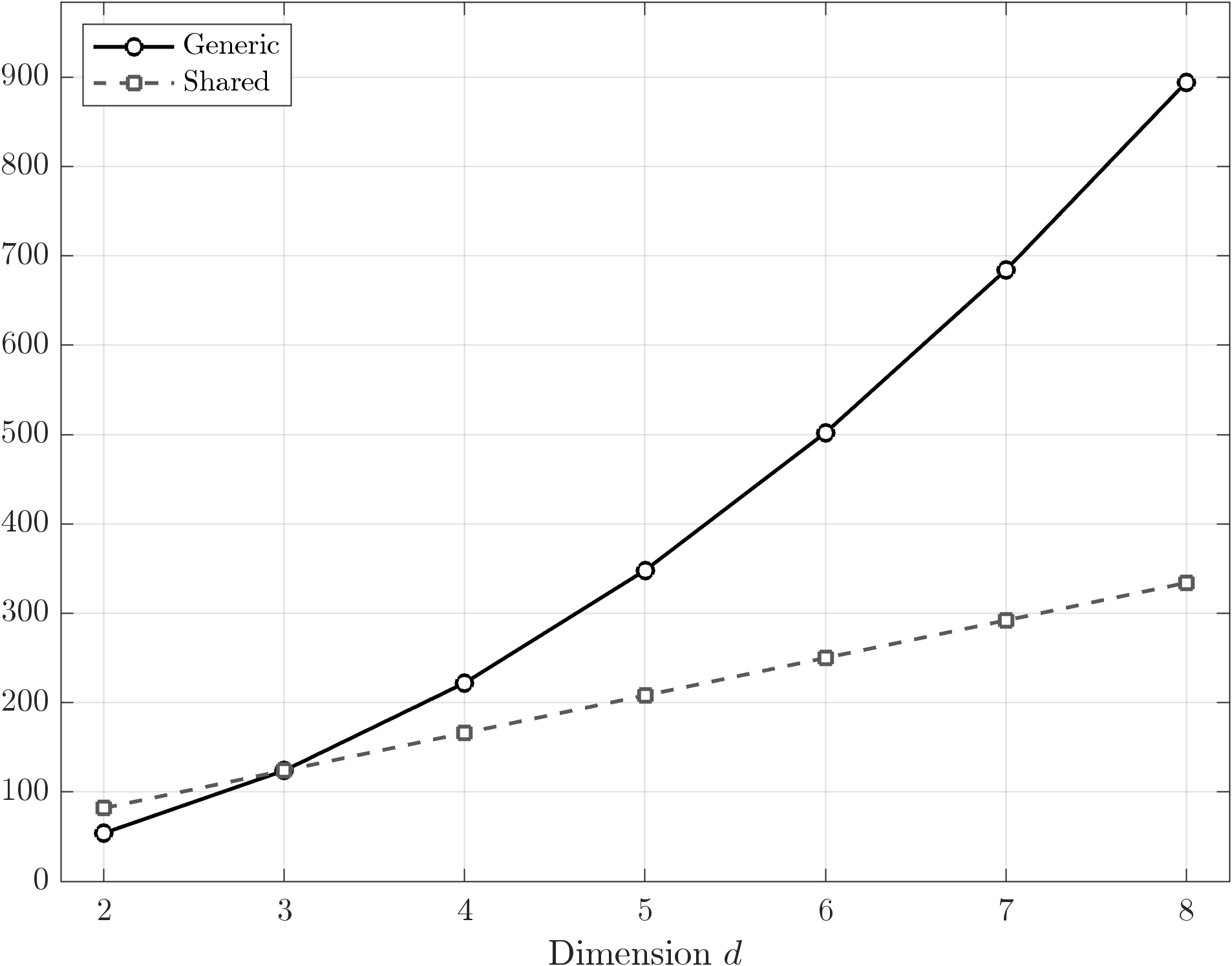}
\par\small (a)
\end{minipage}\hfill
\begin{minipage}{0.45\textwidth}
\centering
\includegraphics[width=\linewidth]
{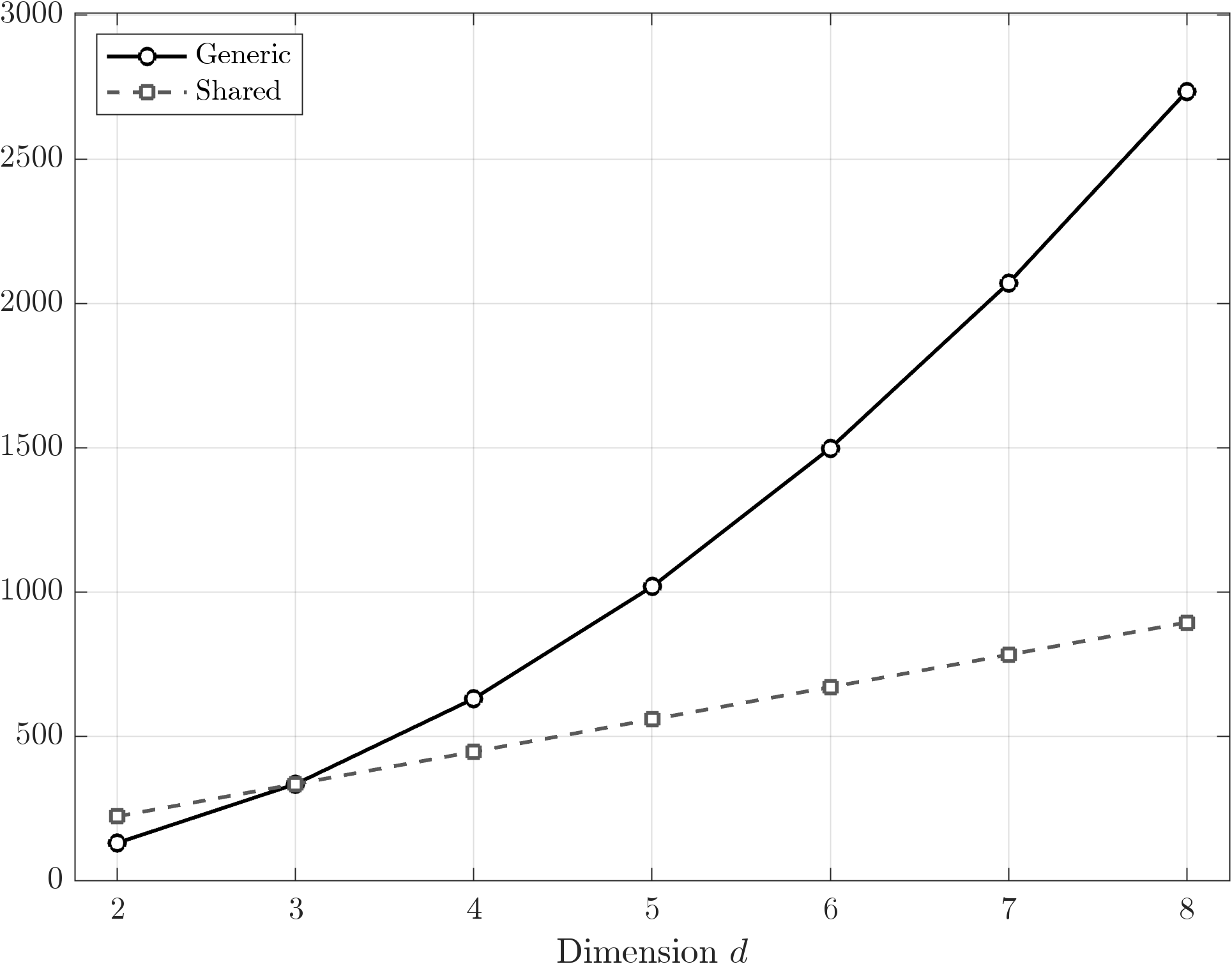}
\par\small (b)
\end{minipage}
\caption{Bulk gate counts for the generic and shared encodings of the Laplacian with Legendre bases: (a) $N=4$ and (b) $N=8$ coefficients per axis. Each multicontrolled gate counts as one gate.}
\label{fig:laplacian-operations}
\end{figure}

The generic encoding implements $d(d-1)$ conversion factors across the tensor terms, whereas the shared encoding uses $d$ conversions and $d$ inverse conversions within the corrections. \Cref{fig:laplacian-operations} shows that the generic count grows quadratically in $d$ and the shared count linearly. The shared encoding uses more gates at $d=2$, the same number at $d=3$, and fewer for $d\ge4$. The growth in $d$ agrees with \cref{prop:gate-complexity}.

\subsection{Solution-state simulation}
\label{subsec:numerical-solution}
Finally, we use the encodings in a linear solver and simulate the normalized solution states. We consider the generic and shared tau encodings for the two-dimensional Poisson problem on the domain $\Omega=[-1,1]^2$:
\begin{equation*}
    \begin{cases}
    \Delta u=f,&x\in(-1,1)^2,\\
    u=0,&x\in\partial\Omega,
    \end{cases}
\end{equation*}
with the exact solution $u(x_1,x_2)=(1-x_1^2)(1-x_2^2)e^{x_1x_2}$. We use tensor-product Legendre polynomials with $(N_1,N_2)=(4,4)$. The right-hand side $b_\tau$ is nonseparable: reshaped as a $4\times4$ matrix, it has a second-to-first singular-value ratio of $0.263$. We omit the superscript $(2)$ on $A_\tau$, $b_\tau$, $U_\tau$, $\alpha_\tau$, and $\kappa_{\text{eff}}$ in this subsection.

To test the generic encoding beyond the Laplacian, we also solve $\mathcal L u=f$ with
\begin{equation*}
    \mathcal L=-\Delta-\partial_{x_1}\partial_{x_2}+I,
\end{equation*}
using the same exact solution, basis, truncation sizes, and boundary conditions, with $f=\mathcal L u$. This operator has four tensor terms.

We use the Chebyshev approximation of $1/x$ in \cite{ChildsKothariSomma2017} with approximation parameter $10^{-3}$. This parameter determines the polynomial degree; the resulting solution-state error is reported separately. The effective condition number is computed by SVD of the assembled tau matrix and used to select the inverse-polynomial parameters. The normalization and effective condition number are reported in \cref{tab:solution-state}. For the Laplacian comparison, both encodings use the same $A_\tau$, $b_\tau$, normalization, and inverse-polynomial parameters. The normalized $b_\tau$ is initialized directly in the simulator.

We simulate a quantum walk for the Hermitian dilation of $A_\tau/\alpha_\tau$, in which each step applies $U_\tau$ and $U_\tau^\dagger$ once. The polynomial terms are accumulated classically, and an independent Chebyshev recurrence on the dilation checks the walk output. The success probability is computed before amplitude amplification. It equals the squared norm of the polynomial output divided by the squared sum of the absolute coefficients \cite{ChildsKothariSomma2017}.

\begin{table}[ht!]
\centering
\caption{Ideal solution-state simulations for $16\times16$ tau systems.
The mixed operator is
$\mathcal L=-\Delta-\partial_{x_1}\partial_{x_2}+I$.
Encoding ancillas are counted as in \cref{prop:multidim-encoding}.
Gate counts refer to the complete tau encoding, with each multicontrolled gate counted once. State errors are Euclidean distances to the normalized solution of $A_\tau\hat u=b_\tau$, minimized over an overall sign. Success probabilities are calculated before amplitude amplification.}
\label{tab:solution-state}
\small
\setlength{\tabcolsep}{4pt}
\begin{tabular}{lrrr}
\hline
Quantity
& \shortstack{Generic\\Laplacian}
& \shortstack{Shared\\Laplacian}
& \shortstack{Generic\\mixed operator}\\
\hline
$\alpha_\tau$
& $20.8571$ & $20.8571$ & $24.7602$\\
$\kappa_{\text{eff}}$
& $22.0377$ & $22.0377$ & $28.2662$\\
Encoding ancillas
& $7$ & $8$ & $9$\\
Gates per encoding call
& $132$ & $160$ & $204$\\
Walk steps
& $573$ & $573$ & $755$\\
Calls to $U_\tau$ and $U_\tau^\dagger$
& $1146$ & $1146$ & $1510$\\
Relative tau block error
& $4.71\times10^{-16}$ & $5.61\times10^{-16}$
& $4.69\times10^{-16}$\\
Walk/recurrence consistency error
& $9.08\times10^{-16}$ & $1.10\times10^{-15}$
& $1.22\times10^{-15}$\\
Normalized solution-state error
& $8.87\times10^{-7}$ & $8.87\times10^{-7}$
& $9.91\times10^{-7}$\\
Polynomial-LCU success probability
& $5.01\times10^{-3}$ & $5.01\times10^{-3}$
& $3.49\times10^{-3}$\\
\hline
\end{tabular}
\end{table}

The state errors in \cref{tab:solution-state} are below $10^{-6}$ in all three cases, so the encodings yield the correct solution states. The two Laplacian encodings give the same output up to $8.8\times10^{-16}$. The shared encoding uses more gates in this small two-dimensional case, consistent with \cref{fig:laplacian-operations}. These simulations do not include amplitude amplification or classical output extraction, and the algorithm of \cite{Costa2022} used in \cref{subsec:conditioning} is not simulated.

\section{Conclusions}
\label{sec:conclusions}
This work presents explicit block encodings for boundary value problems in arbitrary dimensions, based on spectral tau discretizations in Jacobi coefficient space. By encoding the banded bulk matrix and the rank-one boundary rows separately, the approach accommodates variable coefficients and general boundary conditions, and allows either part to be changed without recompiling the other.

Using test problems in one to three dimensions, we demonstrate that the discretizations converge spectrally and that the circuits reproduce the tau matrices to rounding error. The gate count per call is linear in the number of coefficients per dimension, and a shared encoding makes it nearly linear in the dimension for the Laplacian. The proposed encodings offer the potential for spectrally accurate quantum solvers for boundary value problems with variable coefficients and general boundary conditions.

\section*{Acknowledgments}
Generative AI tools such as ChatGPT and Claude were used to assist with code development, and to check the derivations and improve the clarity of the manuscript. After using AI tools, the authors
have carefully reviewed, edited and polished the manuscript, and take full responsibility for the content.

\clearpage
\bibliographystyle{siamplain}
\bibliography{references}
\end{document}